\documentclass[11pt,reqno]{amsart}
\usepackage[T1]{fontenc}
\usepackage{lmodern}
\usepackage{amsmath,amssymb,amsthm,mathtools}
\usepackage[hidelinks]{hyperref}
\hypersetup{pdftitle={Local and 2-Local Rigidity on C*-Algebras},
  pdfauthor={Yulong Tian and Jinli Xu},
  pdfsubject={Operator algebras},
  pdfkeywords={C*-algebras, weak-2-local derivations, local algebra automorphisms, 2-local algebra automorphisms, Jordan automorphisms, von Neumann algebras},
  bookmarksnumbered=true}
\usepackage[margin=1.15in]{geometry}
\usepackage{microtype}
\newtheorem{theorem}{Theorem}[section]
\newtheorem{lemma}[theorem]{Lemma}
\newtheorem{proposition}[theorem]{Proposition}
\newtheorem{corollary}[theorem]{Corollary}
\newtheorem{maintheorem}{Theorem}

\theoremstyle{definition}
\newtheorem{definition}[theorem]{Definition}
\newtheorem{example}[theorem]{Example}
\theoremstyle{remark}

\newcommand{\C}{\mathbb C}
\newcommand{\R}{\mathbb R}

\newcommand{\sa}{\mathrm{sa}}
\newcommand{\Aut}{\operatorname{Aut}_*}
\newcommand{\LocAut}{\operatorname{2LocAut}_*}
\newcommand{\Autalg}{\operatorname{Aut}_{\mathrm{alg}}}
\newcommand{\LocAutalg}{\operatorname{2LocAut}_{\mathrm{alg}}}
\newcommand{\Ad}{\operatorname{Ad}}
\newcommand{\Tr}{\operatorname{Tr}}
\newcommand{\Der}{\operatorname{Der}}
\newcommand{\WLocDer}{\operatorname{W2LocDer}}
\newcommand{\LocDer}{\operatorname{2LocDer}}
\newcommand{\id}{\operatorname{id}}
\newcommand{\Span}{\operatorname{span}}
\newcommand{\I}{\mathcal I}
\newcommand{\her}{\operatorname{her}}
\newcommand{\one}[1]{\mathbf{1}_{\{#1\}}}

\newcommand{\ip}[2]{\langle #1,#2\rangle}
\newcommand{\N}{\mathbb N}
\newcommand{\dist}{\operatorname{dist}}
\newcommand{\ran}{\operatorname{ran}}
\newcommand{\step}[1]{\par\smallskip\noindent\emph{#1.}\enspace}
\numberwithin{equation}{section}
\allowdisplaybreaks[2]
\title[Local and 2-local rigidity on $C^*$-algebras]{Local and 2-Local Rigidity on $C^*$-Algebras}
\author[Yulong Tian]{Yulong Tian\textsuperscript{*}}
\address{Department of Mathematics, Northeast Forestry University, Harbin, P. R. China}
\email{tylmath@nefu.edu.cn}
\author{Jinli Xu}
\address{Department of Mathematics, Northeast Forestry University, Harbin, P. R. China}
\email{jclixv@qq.com}
\thanks{\textsuperscript{*}Corresponding author.}
\date{}
\begin{document}
\begin{abstract}
Every weak-2-local derivation on a $C^*$-algebra is a bounded complex-linear derivation.
The proof uses Kadison's transitivity theorem and finite-dimensional compressions,
answering questions of Cabello and Peralta and of Yang and Fang.
We also classify complex-linear local algebra automorphisms of separable $C^*$-algebras.
Each is a bounded Jordan automorphism and is the composition of an algebra automorphism with
transposition on a family of matrix direct summands.
Only finitely many transposed summands can have size at least three, and on the transposed two-by-two
summands every element must be asymptotically scalar. These conditions are sufficient.
Every 2-local algebra automorphism of a separable $C^*$-algebra is an algebra automorphism,
even without assuming linearity. Both the map and its inverse are completely bounded.
Finally, we classify surjective complex-linear local algebra
automorphisms of arbitrary von Neumann algebras.
On algebras of type~$\mathrm{II}_1$ they are multiplicative, which answers a question of Liu and
Wong.
\end{abstract}
\maketitle

\section{Introduction}\label{sec:intro}
A natural question in the theory of operator algebras is whether a map that agrees locally with
members of a given class must itself belong to that class. We study this question for derivations
and algebra automorphisms of $C^*$-algebras. For derivations, we show that even a weak form of
two-point agreement implies global rigidity. For automorphisms, the answer depends both on the
notion of locality and on the structure of the underlying algebra. In the separable case, two-point
agreement forces a map to be an algebra automorphism. We also classify all complex-linear local
algebra automorphisms in this setting and identify the precise obstructions to multiplicativity.

Kadison \cite{KadisonLocal} and Larson and Sourour \cite{LarsonSourour} initiated the study of local
derivations and local automorphisms. Johnson \cite{Johnson} showed that linear local derivations from
a $C^*$-algebra into a Banach bimodule are continuous derivations.

\v{S}emrl \cite{Semrl} introduced 2-local derivations and 2-local automorphisms.
He proved that if $H$ is a separable infinite-dimensional Hilbert space, then every 2-local derivation
on $B(H)$ is a derivation and every 2-local algebra automorphism of $B(H)$ is an algebra
automorphism.

For $M_n(\C)$, Moln\'ar \cite{Molnar2003} gave a short proof of the result for 2-local algebra
automorphisms, and Kim and Kim \cite{KimKim2004} gave short proofs for 2-local derivations and 2-local
$*$-automorphisms. Moln\'ar also extended the algebra automorphism result to subalgebras of $B(X)$
containing all compact operators, where $X$ is a Banach space with a Schauder basis.

Ayupov and Kudaybergenov extended \v{S}emrl's derivation theorem to $B(H)$ for arbitrary Hilbert
spaces $H$ \cite[Theorem~2.3]{AK2012} and later to all von Neumann algebras \cite{AK} (see also
\cite{Survey}). Huang and Li \cite{HL} reduced the general problem to unital primitive antiliminal
$C^*$-algebras that are not properly infinite.

Essaleh, Peralta and Ram\'irez \cite{EPR,EPRcorr} proved that linear weak-local derivations on
$C^*$-algebras are continuous derivations. Niazi and Peralta \cite[Theorem~2.12 and
Corollary~2.13]{NP} proved rigidity for weak-2-local derivations on finite-dimensional
$C^*$-algebras.

Cabello and Peralta \cite{CP} proved that every weak-2-local $*$-derivation on a $C^*$-algebra is a
$*$-derivation. They established rigidity for general weak-2-local derivations on $B(H)$, $K(H)$,
atomic von Neumann algebras and compact $C^*$-algebras \cite{CP2017}.

Jord\'a and Peralta \cite{JP} showed that rigidity for weak-2-local derivations passes from $A$ to
$C_0(L,A)$ for any locally compact Hausdorff space $L$.
Yang and Fang \cite[Theorems~2.1 and~2.11]{YF} treated finite von Neumann algebras and simple unital
$C^*$-algebras with a separating family of tracial states.
Yang and Hou \cite{YH} proved that every weak$^*$-2-local derivation on a semifinite von Neumann
algebra is a derivation.

Our first theorem answers the questions of Cabello and Peralta \cite[Problems~1.3 and~1.4]{CP2017} and
Yang and Fang \cite[Problems~1.2 and~1.3]{YF}, including the von Neumann algebra case.
\begin{maintheorem}[Theorem~\ref{thm:weakder} and Corollary~\ref{cor:der}]\label{main:A}
Every weak-2-local derivation on a $C^*$-algebra~$A$ is a bounded complex-linear derivation.
In particular,
\[
 \WLocDer(A)=\LocDer(A)=\Der(A).
\]
\end{maintheorem}

Theorem~\ref{main:A} requires neither separability nor a unit. W.~Huang, J.~Li and S.~Li
\cite[Corollary~2.8]{HLL} also obtained the ordinary 2-local case.
For a nonzero irreducible representation $\pi:A\to B(H)$ and a nonzero finite-dimensional subspace
$E\subseteq H$, Kadison transitivity gives a linear section $s_E:B(E)\to A$ of the compression
$c_E(a)=P_E\pi(a)|_E$ such that $E$ reduces every $\pi(s_E(T))$.
The multiplicative defects of $s_E$ annihilate $E$ on both sides, so their images under any derivation
have zero compression. Thus each witness induces a derivation on $B(E)$ and $c_E\circ\Delta\circ s_E$
is weak-2-local. Varying $E$ recovers linearity and the Leibniz rule on $A$.

We write $\Autalg(A)$ for the group of bijective complex-linear multiplicative maps on $A$.
The witnesses need not preserve the involution.
We call a complex-linear map $T:A\to A$ a \emph{local algebra automorphism} if for each $a\in A$ some
$\alpha_a\in\Autalg(A)$ satisfies $T(a)=\alpha_a(a)$.

For a separable infinite-dimensional Hilbert space $H$, Bre\v{s}ar and \v{S}emrl
\cite[Theorem~2]{BS} proved that every local algebra automorphism of the norm-nonseparable
algebra $B(H)$ is an algebra automorphism.
Liu and Wong \cite[Theorem~3.1]{LiuWong} proved the Jordan identity for real rank zero when the range
is a $C^*$-algebra. Both the spectral isometry theorem of Colbrook and Stepaniants \cite{CS} and the
invertibility-preserver theorem of Gogi\'c and Kuzma \cite{GK} assume surjectivity.

Even for full matrix algebras, local algebra automorphisms need not be multiplicative.
Indeed, every complex matrix is similar to its transpose, whereas transposition reverses the order
of multiplication. It is therefore natural to ask whether transposition on matrix direct summands
accounts for all possible failures of multiplicativity.

For each matrix direct summand $J_\lambda\simeq M_{n_\lambda}(\C)$, $n_\lambda\ge2$,
fix matrix coordinates and write $a_\lambda$ for the corresponding component of $a$.
For a family $\mathcal S$ of such summands put
\begin{equation}\label{eq:transpose}
 \tau_{\mathcal S}(a)=a+\sum_{\lambda\in\mathcal S}
             (a_\lambda^{\mathrm t}-a_\lambda)
\end{equation}
whenever the sum converges in norm. Each difference belongs to its own summand.
Thus $\tau_{\mathcal S}$ transposes the selected coordinates and leaves all other coordinates
unchanged. The closed sum of the selected ideals need not have a complement in $A$.

\begin{maintheorem}[Theorems~\ref{thm:jordan} and~\ref{classify}]
Let $A$ be a separable $C^*$-algebra.\label{main:B} The complex-linear local algebra automorphisms of $A$ are
precisely the maps
\[
 T=\tau_{\mathcal S}\circ\Phi,\qquad \Phi\in\Autalg(A),
\]
where only finitely many summands in $\mathcal S$ have size at least three and, for every $a\in A$,
the distances $\dist(a_\lambda,\C 1_2)$ tend to zero off finite subsets of the selected two-by-two
summands. Each such $T$ is a bounded Jordan automorphism.
The family $\mathcal S$ is uniquely determined by $T$.
\end{maintheorem}

Thus nonmultiplicative examples exist exactly when $A$ has a matrix direct summand of size at least
two. With $*$-automorphism witnesses, only summands of size two can be transposed
(Corollary~\ref{reflexivity}). The multiplicative case answers Mori's Question~4.11 \cite{Mori} about
$*$-endomorphisms of unital separable $C^*$-algebras (Corollary~\ref{cor:localend}).

Two points already detect the reversal of products. Suppose that a complex-linear
2-local algebra automorphism has a transposed summand in the decomposition of
Theorem~\ref{main:B}. Take $p=e_{11}$ and $u=e_{12}$ in that summand.
Since $pu=u$, a common witness at $\Phi^{-1}(p)$ and $\Phi^{-1}(u)$ would give
$p^{\mathrm t}u^{\mathrm t}=u^{\mathrm t}$, whereas $p^{\mathrm t}u^{\mathrm t}=0$.

We now drop the assumption of linearity.
Moln\'ar \cite{Molnar2019} strengthened the classical 2-local $*$-automorphism result on $B(H)$.
Ayupov, Kudaybergenov and Kalandarov \cite{AKK} established rigidity for 2-local algebra automorphisms
on $AW^*$-algebras without finite type~I direct summands.
By \cite{CP}, every 2-local $*$-homomorphism between $C^*$-algebras is a $*$-homomorphism,
so the 2-local $*$-automorphism problem reduces to surjectivity.
For algebra automorphisms we must also establish linearity and multiplicativity.

\begin{maintheorem}[Theorem~\ref{thm:2alg}]\label{main:C}
Every 2-local algebra automorphism $\Delta$ of a separable $C^*$-algebra $A$ is an algebra
automorphism. In particular,
\[
 \LocAutalg(A)=\Autalg(A).
\]
Both $\Delta$ and $\Delta^{-1}$ are completely bounded.
\end{maintheorem}

Theorem~\ref{main:B} derives surjectivity from the one-point condition on a separable algebra.
For arbitrary von Neumann algebras we assume surjectivity.
Liu and Wong \cite[Theorem~2.3]{LiuWong} obtained the Jordan identity in this setting and proved
multiplicativity for properly infinite algebras.
They asked whether a surjective linear local automorphism of a type~$\mathrm{II}_1$ von Neumann
algebra can be an anti-automorphism \cite[Problem~2.4]{LiuWong}.

\begin{maintheorem}[Theorem~\ref{vntheorem}]\label{main:D}
Let $M$ be a von Neumann algebra. The surjective complex-linear local algebra automorphisms of $M$ are
precisely the maps $\tau\circ\Phi$ with $\Phi\in\Autalg(M)$, where, for a central decomposition
\[
 M=M_0\oplus M_2(B)\oplus\bigoplus_{j=1}^{r} M_{n_j}(\C),
 \qquad r<\infty,\quad n_j\ge3,
\]
$B$ is an abelian von Neumann algebra and $\tau$ is the identity on $M_0$ and the matrix transpose on
the other summands. Any of the three parts may be absent.
\end{maintheorem}
The answer to Liu and Wong's question is therefore negative.
Every such map on a type~$\mathrm{II}_1$ algebra is multiplicative (Corollary~\ref{II1}).

\subsection*{Organization of the proofs}
Section~\ref{sec:der} proves Theorem~\ref{main:A}.
Section~\ref{sec:auto} constructs a family of pure states with jointly faithful GNS
representations. In Section~\ref{sec:2alg} we normalize the 2-local map at two self-adjoint
elements. Invariance of the chosen states gives pointwise similarities via the GNS
quotients. Rank-one tests and a trace calculation in an eigenbasis give a single
similarity in each representation. Cyclicity then yields Theorem~\ref{main:C}.

For Theorem~\ref{main:B}, Subsection~\ref{atomic} describes the action of the Jordan maps
of Lemma~\ref{lem:central} on atomic summands. Section~\ref{sec:local} proves surjectivity
in the multiplicative case. A single element controls both the chosen state supports and
a dense family of lines in the representation spaces. Sections~\ref{sec:corners} and~\ref{sec:jordan} recover the Jordan identity and
boundedness from one-point agreement alone. After normalization the second iterate is multiplicative,
so the preceding surjectivity theorem applies. Section~\ref{class} identifies the summands on which
multiplication is reversed. A three-dimensional weighted shift rules out infinitely many
transposed summands of size at least three. Alternating tests on two-dimensional fibers
yield the asymptotic scalar condition.
The three-dimensional argument (Lemmas~\ref{obstruct} and~\ref{lem:large-dim}) is independent
of separability and also applies to Theorem~\ref{main:D} in Section~\ref{von}.

\section{Preliminaries and conventions}\label{sec:prelim}
All $C^*$-algebras are complex. We write $A_{\sa}$ for the self-adjoint part of $A$,
$A_+$ for its positive cone and $S(A)$ for its state space.
Ideals are closed and two-sided unless otherwise stated.
We write $\widetilde A$ for the minimal unitization of $A$, with $\widetilde A=A$ if $A$ is unital.

Inner products are linear in the first variable. Representations are $*$-representations.
We denote the GNS triple of a state $\omega$ by $(\pi_\omega,H_\omega,\xi_\omega)$.
A family of representations $(\pi_n)$ is \emph{jointly faithful} if $\bigcap_n\ker\pi_n=\{0\}$.

A complex-linear multiplicative map $A\to A$ is an algebra endomorphism.
It is a $*$-endomorphism if it preserves the involution.
We write $\Autalg(A)$ for the group of bijective algebra endomorphisms and $\Aut(A)$ for its subgroup
of $*$-automorphisms. Write $\Ad(S)(x)=SxS^{-1}$ for invertible $S$.
By Gardner's theorem \cite{Gardner} (see also \cite[Theorem~2.3]{Pitts}), an algebra isomorphism
between $C^*$-algebras is bounded and has bounded inverse.
For a $C^*$-subalgebra $B\subseteq B(H)$, every algebra isomorphism $A\to B$ has the form
$\Ad(S)\circ\gamma$, where $\gamma:A\to B$ is a $*$-isomorphism and $S\in B(H)$ is positive and
invertible with $SBS^{-1}=B$.

We denote by $\Der(A)$ the space of complex-linear maps $D:A\to A$ satisfying $D(ab)=D(a)b+aD(b)$.
Such maps are bounded by Ringrose's theorem \cite[Theorem~2]{Ringrose}.

\begin{definition}\label{def:2der}
A mapping $\Delta:A\to A$ is a \emph{2-local derivation} if for every $x,y\in A$ there is a derivation
$D_{x,y}\in\Der(A)$ satisfying
\[
 D_{x,y}(x)=\Delta(x),\qquad D_{x,y}(y)=\Delta(y).
\]
Write $\LocDer(A)$ for the collection of these mappings.
\end{definition}
\begin{definition}\label{def:weakder}
A mapping $\Delta:A\to A$ is a \emph{weak-2-local derivation} if, for every $x,y\in A$ and every
$\varphi\in A^*$ (the complex Banach dual), there exists a derivation $D_{x,y,\varphi}\in\Der(A)$ such
that
\[
 \varphi(\Delta(x))=\varphi(D_{x,y,\varphi}(x)),\qquad
 \varphi(\Delta(y))=\varphi(D_{x,y,\varphi}(y)).
\]
Write $\WLocDer(A)$ for the collection of these mappings. Evidently,
\[
 \Der(A)\subseteq\LocDer(A)\subseteq\WLocDer(A).
\]
\end{definition}
\begin{definition}\label{def:2aut}
A mapping $\Delta:A\to A$ is a \emph{2-local algebra automorphism} if for every $x,y\in A$ there is an
$\alpha_{x,y}\in\Autalg(A)$ satisfying
\[
 \alpha_{x,y}(x)=\Delta(x),\qquad \alpha_{x,y}(y)=\Delta(y).
\]
Write $\LocAutalg(A)$ for the collection of such mappings.
If the witnesses can always be chosen in $\Aut(A)$, we call $\Delta$ a \emph{2-local $*$-automorphism}
and write $\LocAut(A)$ for the corresponding collection.
\end{definition}

\begin{definition}\label{def:localend}
A \emph{local algebra automorphism} of $A$ is a complex-linear map $T:A\to A$ satisfying
\begin{equation}\label{eq:pointwise}
 \text{for each }a\in A\text{ there exists }\alpha_a\in\Autalg(A)
 \text{ such that }T(a)=\alpha_a(a).
\end{equation}
We call $\alpha_a$ a \emph{witness} at $a$. If the witnesses can always be chosen in $\Aut(A)$,
we call $T$ a \emph{local $*$-automorphism}. In the multiplicative case we also say that the
endomorphism $T$ is locally an algebra automorphism or locally a $*$-automorphism, respectively.
\end{definition}

We impose no a priori linearity or continuity on any of the 2-local maps.
Each linear map satisfying \eqref{eq:pointwise} is injective, since every witness is injective,
and it fixes the identity if $A$ is unital. For nonunital $A$ its extension
\begin{equation}\label{eq:unit}
 \widetilde T(a+\lambda1)=T(a)+\lambda1
\end{equation}
satisfies \eqref{eq:pointwise} on $\widetilde A$ by extending each witness unitally.
For the scalar quotient $q:\widetilde A\to\C$ we have $q\circ\widetilde T=q$.
Thus if $\widetilde T$ is onto, it maps $\ker q=A$ onto itself.

We call a complex-linear map $L$ a \emph{Jordan map} if it preserves squares.
By polarization it preserves $x\circ y=(xy+yx)/2$, and
\begin{equation}\label{jtriple}
 L(xyx)=L(x)L(y)L(x)
\end{equation}
by $xyx=2x\circ(x\circ y)-x^2\circ y$. A bijective Jordan map is a \emph{Jordan automorphism}.

We identify $A^{**}$ with the enveloping von Neumann algebra of $A$, in which $A$ is
weak$^*$ dense. We use \emph{normal} to mean weak$^*$ continuous. Every nondegenerate
representation $\pi$ of $A$ extends uniquely to a normal surjective $*$-homomorphism
$\pi^{**}:A^{**}\to\pi(A)''$ \cite[III.5.2.6--9]{Blackadar}.
Multiplication is separately weak$^*$ continuous \cite[I.3.2.1]{Blackadar}.
Thus for a bounded Jordan map $L$, taking weak$^*$ limits in the Jordan product
identity one variable at a time shows that $L^{**}$ is Jordan.

We use Kadison's transitivity theorem \cite[Theorem~1]{Kadison} with the norm control
of \cite[Theorem~II.6.1.13]{Blackadar}. Let $\pi:A\to B(H)$ be a nonzero irreducible
representation and $E\subseteq H$ a finite-dimensional subspace. For $T\in B(H)$ and
$\delta>0$ there exists $a\in A$ such that
\[
 \pi(a)|_E=T|_E,\qquad \|a\|<\|T\|+\delta.
\]
If $T$ is self-adjoint or positive, $a$ may be chosen self-adjoint or positive, respectively.
In particular, $\pi(A)\xi=H$ for every $\xi\ne0$ by taking $E=\C\xi$.

For a subset $D\subseteq A$ let $\I(D)$ be the closed ideal it generates and write $\I(d)=\I(\{d\})$.
For $d\ge0$ let $\her(d)=\overline{dAd}$ and write $s(d)$ for the support projection of $d$ in
$A^{**}$. For a hereditary $C^*$-subalgebra $D$ of $A$, we identify $D^{**}$ with the
weak$^*$ closure of $D$ in $A^{**}$. Its unit $p$ is the open support projection of $D$, and
\[
 D^{**}=pA^{**}p,\qquad D=A\cap pA^{**}p.
\]
Indeed, $DAD\subseteq D$ \cite[Proposition~II.3.4.2(i)]{Blackadar} gives
$D^{**}A^{**}D^{**}\subseteq D^{**}$ by separate weak$^*$ continuity.
Taking $p$ in both outer positions gives the first equality, and the second follows
from $A\cap D^{**}=D$ by Hahn--Banach. For an ideal $J$, the support $z_J$ is
central and $J^{**}=z_JA^{**}$ \cite[III.5.2.11]{Blackadar}.

If $D$ is separable, it has a strictly positive contraction. For any such $h\in D$,
$\overline{Dh}=D$ and $(h^{1/m})_{m\ge1}$ is an approximate identity for $D$
\cite[II.4.1.4, II.4.2.1 and~II.4.2.4]{Blackadar}. In particular,
$h^{1/m}\to p$ weak$^*$ and $s(h)=p$.

The algebra $C^*(h)$ is generated without adjoining a unit unless otherwise specified.
A copy of a $C^*$-algebra means a $*$-isomorphic copy.

\section{Weak-2-local derivations on arbitrary \texorpdfstring{$C^*$}{C*}-algebras}\label{sec:der}
\subsection{Annihilators and finite-dimensional compression}
Fix a nonzero irreducible representation $\pi:A\to B(H)$.
For each nonzero finite-dimensional subspace $L\subseteq H$, let $P_L$ be the orthogonal projection
onto $L$, and define
\[
 c_L(a)=P_L\pi(a)|_L\in B(L),\qquad
 N_L=\{a\in A:\pi(a)|_L=\pi(a^*)|_L=0\}.
\]
The map $c_L$ is bounded and complex-linear. The two conditions defining $N_L$ amount to
$\pi(a)P_L=P_L\pi(a)=0$. In particular $N_L$ is a closed $*$-subalgebra of $A$.

\begin{lemma}\label{lem:annihilation}
Fix a nonzero finite-dimensional subspace $L\subseteq H$.
\begin{enumerate}
 \item For every $D\in\Der(A)$ and every $z\in N_L$, one has $c_L(D(z))=0$.
 \item If $\Delta\in\WLocDer(A)$ and $a,b\in A$ satisfy $a-b\in N_L$, then
 \begin{equation}\label{eq:compression-invariance}
  c_L(\Delta(a))=c_L(\Delta(b)).
 \end{equation}
\end{enumerate}
\end{lemma}
\begin{proof}
For $z\in (N_L)_+$, its positive square root $w=z^{1/2}$ belongs to $N_L$, since $N_L$ is a
$C^*$-subalgebra. As $\pi(w)P_L=P_L\pi(w)=0$, the Leibniz rule gives
\[
 c_L(D(z))=c_L(D(w)w+wD(w))=0.
\]
Every element of $N_L$ is a complex-linear combination of positive elements of $N_L$.
Linearity of $D$ and $c_L$ proves the first assertion.

For the second assertion, take an arbitrary $\psi\in B(L)^*$ and apply the weak-2-local condition to
$(a,b)$ with the single functional $\varphi=\psi\circ c_L\in A^*$.
For the resulting common witnessing derivation $D$, the first assertion yields
\begin{align*}
 \psi\bigl(c_L(\Delta(a))-c_L(\Delta(b))\bigr)
 &=\psi\bigl(c_L(D(a-b))\bigr)=0.
\end{align*}
Since the dual of $B(L)$ separates points, \eqref{eq:compression-invariance} follows.
\end{proof}

\begin{lemma}\label{lem:matrix-lift}
Let $E\subseteq H$ be a nonzero finite-dimensional subspace.
There exists a complex-linear section $s_E:B(E)\to A$ of $c_E$ such that $E$ reduces every
$\pi(s_E(T))$, $T\in B(E)$. Every such section has the following properties.
\begin{enumerate}
 \item For every $D\in\Der(A)$, the map $d_D=c_E\circ D\circ s_E:B(E)\to B(E)$ is a derivation.
 \item If $\Delta\in\WLocDer(A)$, then $F_E=c_E\circ\Delta\circ s_E:B(E)\to B(E)$ is a complex-linear
 derivation.
\end{enumerate}
\end{lemma}
\begin{proof}
Choose a real basis $(h_j)_{j=1}^{n^2}$ of $B(E)_{\sa}$, where $n=\dim E$.
This is also a complex basis of $B(E)$. Extend each $h_j$ to a self-adjoint operator on $H$ by zero on
$E^\perp$. By Kadison transitivity, there is a self-adjoint $a_j\in A$ with $\pi(a_j)|_E=h_j$.
Self-adjointness ensures that $E$ reduces $\pi(a_j)$.
Extending $h_j\mapsto a_j$ complex-linearly gives the required section.
For any such section $s_E$, the reducing property and $c_E\circ s_E=\id_{B(E)}$ imply
\begin{equation}\label{eq:lift-action}
 \pi(s_E(T))|_E=T,\qquad \pi(s_E(T)^*)|_E=T^*.
\end{equation}
Write $s=s_E$ and set $\mathcal B_E=\{a\in A:\pi(a)P_E=P_E\pi(a)\}$.
Restriction to $E$ makes $c_E$ a $*$-homomorphism on $\mathcal B_E$ with kernel $N_E$.
Indeed, the represented operators are block diagonal and the $E$-block vanishes precisely on $N_E$.
Since $s$ takes values in $\mathcal B_E$ and $c_Es$ is the identity, for $T,U\in B(E)$ we have
\[
 s(TU)-s(T)s(U)\in N_E.
\]
By Lemma~\ref{lem:annihilation}(1), $c_E(D(s(TU)))=c_E(D(s(T)s(U)))$.
The Leibniz rule for $D$ and the reducing property give
\begin{align*}
 d_D(TU)
 &=c_E(D(s(T))s(U)+s(T)D(s(U)))\\
 &=d_D(T)U+T d_D(U).
\end{align*}
The last equality uses $\pi(s(U))|_E=U$ on the right and $P_E\pi(s(T))=TP_E$ on the left,
viewing $P_E$ here as a map into $E$. Thus $d_D$ is a complex-linear derivation.

Now let $\Delta\in\WLocDer(A)$. For any $S,T\in B(E)$ and $\psi\in B(E)^*$, apply its defining
condition to $(s(S),s(T))$ with $\varphi=\psi\circ c_E$. The resulting $D\in\Der(A)$ satisfies
\[
 \psi(F_E(S))=\psi(d_D(S)),\qquad
 \psi(F_E(T))=\psi(d_D(T)).
\]
Thus $F_E$ is weak-2-local on $B(E)$. The conclusion follows from Niazi and Peralta
\cite[Theorem~2.12]{NP} (see also \cite[Theorem~1.2]{CP2017}).
We give a short alternative proof of the finite-dimensional case, combining trace duality
(cf.~\cite{YF}) with Herstein's theorem on Jordan derivations~\cite{Herstein}.

Write $F=F_E$ and let $\Tr$ be the ordinary matrix trace.
Every derivation on $B(E)$ is inner.
Apply the weak-2-local condition to $X,Y\in B(E)$ with the functional
$Z\mapsto\Tr(CZ)$. For $\lambda,\mu\in\C$ we obtain
\[
 \Tr\bigl(C(\lambda F(X)+\mu F(Y))\bigr)=0
 \quad\text{whenever }[C,\lambda X+\mu Y]=0.
\]
Indeed, writing $Z=\lambda X+\mu Y$ and $[V,\cdot]$ for the common witness, the trace on the left
equals $\Tr(C[V,Z])=\Tr([Z,C]V)$. Taking $C=X$, $(\lambda,\mu)=(1,0)$ gives $\Tr(XF(X))=0$.
Taking $C=X+Y$, $(\lambda,\mu)=(1,1)$ then yields
\begin{equation}\label{eq:trace-skew}
 \Tr(XF(Y))=-\Tr(YF(X))\qquad(X,Y\in B(E)).
\end{equation}
Using \eqref{eq:trace-skew} and the bilinearity of the trace pairing, we obtain, for all $Z\in
B(E)$,
\[
 \Tr\bigl(Z(F(\lambda X+\mu Y)-\lambda F(X)-\mu F(Y))\bigr)=0,
\]
so nondegeneracy of the trace pairing implies complex linearity.
Taking $C=X^2$, $(\lambda,\mu)=(1,0)$ also gives $\Tr(X^2F(X))=0$.
Substituting $X+tY$ and comparing the coefficient of $t$ gives
\[
 \Tr\bigl(X^2F(Y)+(XY+YX)F(X)\bigr)=0.
\]
Using \eqref{eq:trace-skew} and cyclicity of the trace, we obtain
\[
 \Tr\bigl(Y(-F(X^2)+F(X)X+XF(X))\bigr)=0.
\]
Thus $F(X^2)=F(X)X+XF(X)$ for all $X$. Since $B(E)\simeq M_n(\C)$ is a prime ring of characteristic
zero, Herstein's theorem on Jordan derivations \cite{Herstein} shows that $F$ is a derivation.
\end{proof}

\subsection{The general rigidity theorem}
\begin{theorem}\label{thm:weakder}
Let $A$ be an arbitrary $C^*$-algebra and $\Delta:A\to A$ a weak-2-local derivation.
Then $\Delta$ is a bounded complex-linear derivation. In particular,
\[
 \WLocDer(A)=\Der(A).
\]
\end{theorem}
\begin{proof}
The assertion is immediate if $A=0$. Fix a nonzero irreducible representation $\pi:A\to B(H)$,
arbitrary $x,y\in A$, scalars $\alpha,\beta\in\C$, and a unit vector $\xi\in H$.
Write $X=\pi(x)$ and $Y=\pi(y)$. To test the Leibniz rule at $\xi$, we need the
two matrix coefficients
\[
 \ip{\pi(\Delta(x))Y\xi}{\xi},\qquad
 \ip{\pi(\Delta(y))\xi}{X^*\xi}.
\]
We collect the test vectors in $K$. To apply \eqref{eq:compression-invariance} on $K$,
we enlarge it to $E$ so that compression to $E$ preserves the actions of $X,Y$
and their adjoints on $K$. Thus we set
\[
 K=\Span_{\C}\{\xi,Y\xi,X^*\xi\},\qquad
 E=K+XK+X^*K+YK+Y^*K.
\]
Choose a section $s=s_E$ as in Lemma~\ref{lem:matrix-lift}, and put
\[
 S=c_E(x),\qquad T=c_E(y),\qquad F=F_E=c_E\circ\Delta\circ s.
\]
By that lemma, $F$ is a complex-linear derivation on $B(E)$.

\emph{Linearity.} For every $\eta\in K$, the definition of $E$ gives
\[
 S\eta=X\eta,\quad S^*\eta=X^*\eta,\quad
 T\eta=Y\eta,\quad T^*\eta=Y^*\eta.
\]
Using \eqref{eq:lift-action}, we obtain
\[
 x-s(S),\quad y-s(T),\quad
 \alpha x+\beta y-s(\alpha S+\beta T)\in N_K.
\]
Let $r_K:B(E)\to B(K)$ denote compression to $K$. Then $c_K=r_K\circ c_E$.
By \eqref{eq:compression-invariance},
\begin{equation}\label{eq:compare-K}
 \begin{aligned}
 c_K(\Delta(x))&=r_K(F(S)),\\
 c_K(\Delta(y))&=r_K(F(T)),\\
 c_K(\Delta(\alpha x+\beta y))&=r_K(F(\alpha S+\beta T)).
 \end{aligned}
\end{equation}
The linearity of $F$ proves that
\begin{equation}\label{eq:linear-defect}
 \ip{\pi(\Delta(\alpha x+\beta y)-\alpha\Delta(x)-\beta\Delta(y))\xi}{\xi}=0.
\end{equation}

\emph{The Leibniz rule.} In general $c_E(xy)$ need not equal $ST$. For the diagonal coefficient
at $\xi$ it suffices to compare $ST$ and $XY$ and their adjoints on $\C\xi$.
Since $Y\xi,X^*\xi\in K$, we have
\[
 ST\xi=SY\xi=XY\xi,\qquad
 (ST)^*\xi=T^*X^*\xi=Y^*X^*\xi.
\]
These two vector identities, together with \eqref{eq:lift-action}, show that $xy-s(ST)\in N_{\C\xi}$.
Applying \eqref{eq:compression-invariance} with $L=\C\xi$ gives
\[
 \ip{\pi(\Delta(xy))\xi}{\xi}=\ip{F(ST)\xi}{\xi}.
\]
The matrix Leibniz rule now yields
\begin{align*}
 \ip{F(ST)\xi}{\xi}
 &=\ip{F(S)T\xi}{\xi}+\ip{SF(T)\xi}{\xi}\\
 &=\ip{F(S)Y\xi}{\xi}+\ip{F(T)\xi}{X^*\xi}\\
 &=\ip{\pi(\Delta(x))Y\xi}{\xi}
    +\ip{\pi(\Delta(y))\xi}{X^*\xi}\\
 &=\ip{\pi(\Delta(x)y+x\Delta(y))\xi}{\xi}.
\end{align*}
The third equality uses the first two identities in \eqref{eq:compare-K}, because every test vector in
those two matrix coefficients belongs to $K$. Consequently,
\begin{equation}\label{eq:leibniz-defect}
 \ip{\pi(\Delta(xy)-\Delta(x)y-x\Delta(y))\xi}{\xi}=0.
\end{equation}

\emph{Separation and boundedness.} For fixed $x,y,\alpha,\beta$, the two defects in
\eqref{eq:linear-defect} and \eqref{eq:leibniz-defect} are independent of $\xi$.
If $B$ is the image of either defect under $\pi$, then $q_B(v)=\ip{Bv}{v}$ vanishes on $H$.
Polarization gives
\[
 4\ip{Bu}{v}=\sum_{j=0}^3 i^j q_B(u+i^jv)=0.
\]
Since the irreducible representations separate points, both defects vanish in $A$.

Ringrose's theorem \cite[Theorem~2]{Ringrose} gives boundedness.
For nonunital $A$ one applies it to the derivation $a+\lambda1\mapsto\Delta(a)$ on $\widetilde A$.
\end{proof}

\begin{corollary}\label{cor:der}
Every 2-local derivation on an arbitrary $C^*$-algebra $A$ is a bounded complex-linear derivation.
In fact,
\[
 \Der(A)=\LocDer(A)=\WLocDer(A).
\]
\end{corollary}
\begin{proof}
Every 2-local derivation is weak-2-local, since the same witness for a pair of points also witnesses
the two scalar identities for every dual functional. Apply Theorem~\ref{thm:weakder}.
\end{proof}

For a von Neumann algebra $M$, the functionals
$\psi\circ c_L\in M^*$ need not belong to the predual $M_*$.
Thus the argument does not cover the weak$^*$-2-local condition, which uses only normal functionals.

\section{Pure-state supports and irreducible representations}\label{sec:auto}
For both automorphism problems we choose a positive element $d$ and a family of pure states together.
If a map satisfying the hypotheses below fixes $d$, its bidual fixes the supports of all the chosen
states. We allow $d$ to lie in a prescribed hereditary subalgebra, as required in
Section~\ref{sec:local}.

For any $C^*$-algebra $A$, we identify its states with their normal extensions to $A^{**}$.
For a nonzero irreducible representation $\pi$ on $H_\pi$, let $z_\pi$ be the central
projection determined by $\ker\pi^{**}=(1-z_\pi)A^{**}$. Then $\pi^{**}$ identifies
the atomic summand $z_\pi A^{**}$ with $\pi(A)''=B(H_\pi)$
\cite[II.6.1.8 and~III.1.1.13]{Blackadar}.

If $\omega$ is pure with GNS triple $(\pi,H_\pi,\xi)$, then $\pi$ is irreducible
\cite[Proposition~II.6.4.8]{Blackadar}. On this summand $\omega$ is the vector
state of $\xi$, and it vanishes on the complementary summand.
Thus its support $p_\omega$ corresponds to the rank-one projection $P_\xi$
\cite[III.2.2.25--26]{Blackadar}. In particular, $p_\omega$ is minimal and
\[
 p_\omega a p_\omega=\omega(a)p_\omega\qquad(a\in A^{**}).
\]
Since $B(H_\pi)$ is a factor, every nonzero projection in $z_\pi A^{**}$ has
central support $z_\pi$ in $A^{**}$.

If $q\in A^{**}$ is a projection at which $\omega$ is the unique normal state taking value $1$,
then $q=p_\omega$. Indeed $p_\omega\le q$, and if $q-p_\omega\ne0$, compressing a normal positive
functional nonzero on this difference and normalizing gives a second such state.

For the rest of this section $A$ is a nonzero separable unital $C^*$-algebra unless
otherwise stated.

\subsection{Jordan maps and supports of ideals}
The following weaker form of locality will also be useful for the maps on corners constructed in
Section~\ref{sec:corners}.
\begin{lemma}\label{lem:central}
Let $U:A\to A$ be a bounded Jordan map such that for each $h=h^*\in A$ there is a
$\beta_h\in\Autalg(A)$ with $U(h)=\beta_h(h)$. Then $U$ is unital and bounded below,
and $U^{**}$ is injective with weak$^*$ closed range. For each ideal $J$ of $A$, put $J'=\I(U(J))$.
Then
\begin{equation}\label{eq:ideal-support}
 U^{**}(z_J)=z_{J'},\qquad U^{**}(z_Jx)=z_{J'}U^{**}(x)
                  \quad(x\in A^{**}).
\end{equation}
\end{lemma}
\begin{proof}
Testing $1$ gives unitality. Write $r$ for spectral radius.
A witness at $a^*a+aa^*$ and the Jordan identity give
\begin{align*}
 \|a\|^2&\le r(a^*a+aa^*)\\
 &=r\big(U(a^*)U(a)+U(a)U(a^*)\big)
 \le 2\|U\|\|a\|\|U(a)\|.
\end{align*}
Thus $U$ is bounded below. For each $\varphi\in A^*$ the functional $U(a)\mapsto\varphi(a)$ on $U(A)$
is bounded. Hahn--Banach gives surjectivity of $U^*$, so $U^{**}$ is injective and its range is $(\ker
U^*)^\perp$.

For $J\ne0$ take a strictly positive contraction $h\in J$.
Both $U$ and $\beta_h$ are bounded and preserve powers, so they agree on $C^*(1,h)$ by polynomial
approximation. The roots $h^{1/m}$ converge weak$^*$ to $z_J$.
Since $\beta_h^{**}$ carries the unit of $J^{**}$ to that of $\beta_h(J)^{**}$, we obtain
\[
 U^{**}(z_J)=\beta_h^{**}(z_J)=z_{\beta_h(J)}.
\]
This projection is central. Taking the Jordan product with $z_J$ gives
$U^{**}(z_Jx)=z_{\beta_h(J)}U^{**}(x)$. In particular $U(J)\subseteq A\cap\beta_h(J)^{**}=\beta_h(J)$.
Conversely $U(h)=\beta_h(h)$ generates $\beta_h(J)$.
This proves \eqref{eq:ideal-support}, including the trivial case $J=0$.
\end{proof}

\subsection{Maximizing states on a prescribed ideal}
An ideal $E$ of $I$ is \emph{essential} if $E$ meets every nonzero ideal
of $I$ nontrivially. A family $(\pi_n)$ is \emph{jointly faithful on $I$} if
$I\cap\bigcap_n\ker\pi_n=\{0\}$.

We use the fact that an ideal $L$ of an ideal $I$ of $A$ is itself an ideal of $A$.
Indeed, if $(u_i)$ is an approximate identity of $I$, then for $a\in A$ and $x\in L$ we have
$ax=\lim_i(au_i)x\in L$ and $xa=\lim_i x(u_i a)\in L$.

\begin{lemma}\label{lem:ideal-states}
Let $D\subseteq A$ be a nonzero hereditary $C^*$-subalgebra, put $I=\I(D)$ and let $(E_k)$ be a
countable family of essential ideals of $I$.
There exist $d\in D_+$ and a countable family of pure states $\omega_n$ of $A$
with GNS representations $\pi_n$ such that
\begin{enumerate}
\item $\I(d)=I$, the $\pi_n$ are jointly faithful on $I$, and
$\pi_n(d)\ne0$, $\pi_n(E_k)\ne0$ for every $n,k$.
\item If $T$ satisfies the hypotheses of Lemma~\ref{lem:central}, $T(I)\subseteq I$ and $T(d)=d$,
then $T^{**}(p_{\omega_n})=p_{\omega_n}$ for every $n$.
\end{enumerate}
\end{lemma}
\begin{proof}
Adjoin $E_0=I$. Choose a countable family $\mathcal L$ of nonzero ideals of $I$,
closed under finite sums, such that every nonzero ideal of $I$ is the closed
sum of the members it contains. Indeed, for a dense sequence $(a_j)$ in the
positive unit ball of $I$, take the ideals generated by nonzero $(a_j-q1)_+$
for positive rational $q$ and close under finite sums. If $a$ is a positive
contraction in an ideal $J$ and $\|a-a_j\|<q$, then $(a_j-q1)_+\in J$ by
passing to the quotient, and $\|a-(a_j-q1)_+\|<2q$.

For any nonzero ideal $J\subseteq I$ let $N_J=\{a\in A:aJ=Ja=0\}$ and
$K_J=\{\rho\in S(A):\rho|_{N_J}=0\}$. This weak$^*$ compact face identifies
with $S(A/N_J)$. Since $a\mapsto z_Ja$ has kernel $N_J$, for $d\in D_+$,
\[
    m_J(d):=\max_{\rho\in K_J}\rho(d)=\|z_Jd\|,\qquad
    m_{J+L}(d)=\max\{m_J(d),m_L(d)\}.
\]
The second formula follows from $z_{J+L}=z_J\vee z_L$ and centrality.

\emph{Uniqueness.} Strictly positive elements form a dense $G_\delta$ in $D_+$.
For density add a small positive multiple of a fixed strictly positive element of the separable
algebra $D$. Indeed, the hereditary subalgebra generated by the sum contains that strictly positive
element. For the $G_\delta$ assertion, fix a dense sequence $(x_j)$ in $D$.
The condition $\overline{dDd}=D$ is equivalent to membership in
\[
 \bigcap_{j,\ell\ge1}\ \bigcup_{a\in D}
 \{d\in D_+:\|x_j-dad\|<1/\ell\}.
\]

For $J\in\mathcal L$, $v$ in a countable dense subset of the positive unit ball
of $D$ and $\ell\ge1$, require that the values at $v$ of all maximizers of $d$
on $K_J$ have diameter less than $1/\ell$. This is open by compactness and
continuity of $m_J$. It is dense because the convex function
$s\mapsto m_J(d+sv)$ is differentiable at arbitrarily small $s>0$.
At each such $s$, every maximizing $\rho$ for $d+sv$ has $\rho(v)$ equal to
the derivative, by taking the two one-sided difference quotients.

For strictly positive $d$ in $D$ we have $\I(d)=I$ and $m_J(d)>0$, since otherwise $d\in N_J$ would
imply $IJ=0$. For a maximizer $\rho$ on $K_J$, the restriction $\rho|_D$ factors through $D/(D\cap
N_J)$, which embeds isometrically into $A/N_J$.
The image of $d$ in this quotient has norm $m_J(d)$ and the induced functional takes this value there.
Hence $\|\rho|_D\|=1$. For a positive contractive approximate identity $(u_i)$ of $D$ we have
$\rho(u_i)\to1$. By Cauchy--Schwarz,
\[
 |\rho(a)-\rho(u_i a u_i)|
 \le 2\|a\|\,\rho((1-u_i)^2)^{1/2}\longrightarrow0
 \qquad(a\in A).
\]
Since $u_i a u_i\in D$, any two maximizers agreeing on $D$ agree on $A$.
The diameter conditions above give agreement on $D$ by density and linearity.

\emph{Nonvanishing.}
For $J\in\mathcal L$ and each $k$ (including $k=0$), put $L=J\cap E_k$.
Any nonzero ideal of $J$ is an ideal of $I$ and hence meets $E_k$ nontrivially.
Thus $L$ is essential in $J$, giving $N_L\cap J=0$.
Both $N_LJ$ and $JN_L$ lie in this intersection, so $N_L=N_J$ and $m_L=m_J$.
Impose the further open condition
\[
     m_J(d)>\max\{\rho(d):\rho\in K_J,\ \rho|_L=0\},
\]
omitting it if the set is empty. For density, start with $d$ strictly
positive in $D$. Take a positive contractive approximate identity $(e_i)$
of $L$. For arbitrarily small $\varepsilon>0$ set
\[
  d_i=d+\varepsilon d^{1/2}e_i d^{1/2}\in D_+,\qquad
  z_Ld_i\longrightarrow (1+\varepsilon)z_Ld \quad\text{weak}^*.
\]
As $\|d_i-d\|\le\varepsilon\|d\|$, this perturbation is arbitrarily small.
Weak$^*$ lower semicontinuity gives
\[
 \liminf_i m_J(d_i)=\liminf_i\|z_Ld_i\|
 \ge (1+\varepsilon)m_J(d)>m_J(d).
\]
The maximum on the right of the required inequality is unchanged because $d_i-d\in L$.
This proves density.

By the Baire category theorem choose $d$ satisfying all the conditions.
For $J\in\mathcal L$, the unique maximizer $\omega_J$ of $d$ on $K_J$ is pure
since its singleton is a face. It is nonzero on $J$ and every $E_k$.
The GNS representations are jointly faithful on $I$,
as a nonzero common kernel there would contain some $J\in\mathcal L$.
Enumerate the states as $(\omega_n)$, with repetitions if necessary.
Each corresponding representation is nonzero on $d$ because $\omega_J(d)=m_J(d)>0$.

\emph{Fixed supports.}
In (2) we cannot assume that $\I(T(J))=J$. We can, however, identify the
maximizing state by the value of the maximum within our family. For $J,L\in\mathcal L$,
\[
 m_J(d)=m_L(d)\quad\Longrightarrow\quad\omega_J=\omega_L.
\]
Both states then maximize $d$ on $K_{J+L}$, since $K_J\cup K_L\subseteq K_{J+L}$
and $m_{J+L}(d)=m_J(d)$. As $J+L\in\mathcal L$, the maximizer on $K_{J+L}$ is unique.

Fix $J\in\mathcal L$, put $m=m_J(d)>0$ and write $p_J=p_{\omega_J}$.
The nonvanishing condition for $k=0$ gives $\omega_J|_J\ne0$.
Since $z_J$ is central and $p_J$ is minimal, $z_Jp_J$ is either $0$ or $p_J$.
The first alternative would imply $\omega_J(a)=0$ for all $a=z_Ja\in J$.
Thus $z_Jp_J=p_J$ and $\omega_J(z_J)=1$.

In the von Neumann algebra $z_JA^{**}$ the element $z_Jd/m$ is a positive contraction at which
$\omega_J$ takes the value $1$. Its powers converge weak$^*$ to the spectral projection
$q_J=z_J\one{m}(d)$, so $\omega_J(q_J)=1$. Conversely, every normal state $\rho$ with $\rho(q_J)=1$
satisfies $\rho(z_J)=1$, hence vanishes on $N_J$, and $\rho(d)=m$ since $dq_J=mq_J$.
Its restriction to $A$ maximizes $d$ on $K_J$, so it equals $\omega_J$ by uniqueness.
By the observation at the beginning of this section,
\[
 p_J=z_J\one{m}(d)=
 \mathop{\mathrm{w}^*\text{-}\!\lim}_{r\to\infty}z_J(d/m)^r .
\]

Now let $T$ be as in (2). Then $J'=\I(T(J))\subseteq I$ is nonzero and $T^{**}(z_J)=z_{J'}$.
As $T$ fixes the powers of $d$, \eqref{eq:ideal-support} gives, for every integer $r\ge1$,
\[
 m_{J'}(d)^r=\|z_{J'}d^r\|=\|T^{**}(z_Jd^r)\|\le \|T\|m^r.
\]
Taking $r$th roots gives $m_{J'}(d)\le m$. Consequently $z_{J'}d/m$ is a positive contraction in
$z_{J'}A^{**}$. Applying $T^{**}$, which is injective and weak$^*$ continuous, to the limit
defining $p_J$ and using the spectral theorem in $z_{J'}A^{**}$, we obtain
\[
 0\ne Q:=T^{**}(p_J)
 =\mathop{\mathrm{w}^*\text{-}\!\lim}_{r\to\infty}(z_{J'}d/m)^r
 =z_{J'}\one{m}(d).
\]

The ideals $L\in\mathcal L$ contained in $J'$ have closed sum $J'$.
Their central projections therefore have supremum $z_{J'}$.
Whenever $z_LQ\ne0$, the identity $z_LQ=z_L\one{m}(d)$ gives $m_L(d)\ge m$.
Since $m_L(d)\le m_{J'}(d)\le m$, we have $m_L(d)=m_J(d)$ and $z_LQ=p_L$.
The comparison of maximizers above gives $\omega_L=\omega_J$, hence $p_L=p_J$.
As $Q\ne0$ and $Q=\bigvee_{L\in\mathcal L,\,L\subseteq J'} z_LQ$, at least one term is nonzero and all
nonzero terms equal $p_J$. Hence $Q=p_J$.
\end{proof}

\begin{corollary}\label{cor:states}
Let $A$ be a nonzero separable unital $C^*$-algebra.
There exist $h\in A_+$ and a countable family of pure states $(\omega_n)_{n\ge1}$ with jointly
faithful GNS representations such that every $\beta\in\Autalg(A)$ fixing $h$ satisfies
\[
 \beta^{**}(p_{\omega_n})=p_{\omega_n},
 \qquad \omega_n\circ\beta=\omega_n\qquad(n\ge1).
\]
\end{corollary}
\begin{proof}
Apply Lemma~\ref{lem:ideal-states} with $D=I=A$ and no additional essential ideals. Take $h=d$.
The first equality follows from part~(2), since $\beta$ is bounded and multiplicative.
For the second, apply $\beta^{**}$ to $p_{\omega_n}a p_{\omega_n}=\omega_n(a)p_{\omega_n}$.
\end{proof}

\subsection{Simultaneous cyclicity in countably many representations}
\begin{lemma}\label{lem:cyclic}
Let $A$ be a separable $C^*$-algebra, let $(\pi_n:A\to B(H_n))_{n\ge1}$ be a family of nonzero
irreducible representations, and let $\xi_n\in H_n$ be unit vectors.
There exists $b=b^*\in A$ such that for every $n$,
\begin{equation}\label{eq:cyclic}
 \overline{\{p(\pi_n(b))\xi_n:p\in\C[z]\}}=H_n.
\end{equation}
In fact, the set of all such $b$ is a dense $G_\delta$ subset of $A_{\sa}$.
\end{lemma}
\begin{proof}
Every nonzero vector in an irreducible representation is cyclic for the represented algebra.
Since $A$ is separable, each $H_n$ is separable.
Choose a dense sequence $(\eta_{nj})_{j\ge1}$ in $H_n$. For $n,j,k\ge1$, put
\[
 U_{n,j,k}=\left\{b\in A_{\sa}:\exists p\in\C[z],\
 \|p(\pi_n(b))\xi_n-\eta_{nj}\|<1/k\right\}.
\]
Each $U_{n,j,k}$ is open, since $b\mapsto p(\pi_n(b))\xi_n$ is norm-continuous for every fixed
polynomial $p$.

\step{Finite-dimensional spectral approximation and cyclicity} Fix $n,j,k$, abbreviate $\pi=\pi_n$,
$H=H_n$, $\xi=\xi_n$, $\eta=\eta_{nj}$, and let $a=a^*\in A$ and $\varepsilon>0$ be given.
Put $T=\pi(a)$. By the spectral theorem, choose a finite spectral step approximation
\[
 S=\sum_{\ell=1}^r t_\ell P_\ell,\qquad \|T-S\|<\varepsilon/4,
\]
where $t_\ell\in\R$ and the $P_\ell$ are pairwise orthogonal spectral projections with $\sum_\ell
P_\ell=I_H$. The subspace
\[
 E=\Span\{P_\ell\xi,P_\ell\eta:1\le\ell\le r\}
\]
contains $\xi,\eta$ and reduces $S$. We perturb $S$ on $E$ to make $\xi$ cyclic there.
More precisely, we choose $R=R^*\in B(E)$ with
\begin{equation}\label{eq:R}
 \|R-S|_E\|<\varepsilon/4,\qquad \Span\{R^\ell\xi:\ell\ge0\}=E.
\end{equation}
Indeed, set $m=\dim E\ge1$ and take an orthonormal basis whose first vector is $\xi$.
Let $R_0$ have entries $1$ on the first superdiagonal and subdiagonal and $0$ elsewhere.
For $0\le\ell<m$, the vector $R_0^\ell\xi$ is in the span of the first $\ell+1$ basis vectors and has
coefficient $1$ along the $(\ell+1)$st basis vector. Thus $\xi$ is cyclic for $R_0$.
For $s\in\R$, set $R_s=(1-s)S|_E+sR_0$. The determinant of the matrix with columns
\[
 \xi,\ R_s\xi,\ \ldots,\ R_s^{m-1}\xi
\]
is a polynomial in $s$ that is nonzero at $s=1$.
Hence there exist real $s$ arbitrarily close to $0$ for which this determinant is nonzero.
For sufficiently small such $s$, take $R=R_s$ to obtain \eqref{eq:R}.

\step{Lifting the perturbation} Put
\[
 D=(R\oplus S|_{E^\perp})-T.
\]
Then $D=D^*$ and $\|D\|\le\|R-S|_E\|+\|S-T\|<\varepsilon/2$.
By Kadison transitivity in the form stated in Section~\ref{sec:prelim}, there is an
$e=e^*\in A$ with $\pi(e)|_E=D|_E$ and $\|e\|<\varepsilon$.
Thus $b'=a+e$ satisfies $\|b'-a\|<\varepsilon$ and $\pi(b')|_E=R$.
Since $\xi$ is cyclic for $R$ and $\eta\in E$, there is a polynomial $p$ satisfying
\[
 p(\pi(b'))\xi=p(R)\xi=\eta.
\]
Thus $b'\in U_{n,j,k}$, which proves density.

By Baire's theorem, $\bigcap_{n,j,k\ge1} U_{n,j,k}$ is a dense $G_\delta$ subset of $A_{\sa}$.
This intersection is precisely the set of elements satisfying \eqref{eq:cyclic}.
\end{proof}

\subsection{Peak elements for pure states}

\begin{lemma}\label{lem:peak}
Let $C$ be a separable unital $C^*$-algebra and $\omega$ a pure state of $C$.
There is a positive contraction $k\in C$ for which $\omega$ is the unique state taking
the value $1$ at $k$ and
\[
 L_\omega:=\{a\in C:\omega(a^*a)=0\}=\overline{C(1-k)}.
\]
If $(\pi,H,\xi)$ is the GNS triple of $\omega$, then the $1$-eigenspace of
$\pi(k)$ is $\C\xi$ and
\[
 \pi(k)^m\xrightarrow[m\to\infty]{\mathrm{SOT}}P_\xi,
\]
where $P_\xi$ is the orthogonal projection onto $\C\xi$ and SOT denotes the strong operator
topology.
\end{lemma}
\begin{proof}
Put $B=L_\omega\cap L_\omega^*$. By \cite[Proposition~II.5.3.2]{Blackadar},
$B$ is a hereditary $C^*$-subalgebra of $C$ and $L_\omega=CB$.
By Section~\ref{sec:prelim}, we may choose a strictly positive contraction $h\in B$
with $\overline{Bh}=B$, taking $h=0$ if $B=0$. Then $k=1-h$ is a positive contraction with
\[
 \omega(k)=1,\qquad L_\omega=CB=\overline{Ch}=\overline{C(1-k)}.
\]
If a state $\rho$ satisfies $\rho(k)=1$, then $\rho(h^2)\le\rho(h)=0$.
By Cauchy--Schwarz, $\rho$ vanishes on $Ch$ and hence on $L_\omega$.
Kadison's theorem \cite[Theorem~2]{Kadison} gives $\rho=\omega$.

By the observation at the start of this section, uniqueness gives $\one{1}(k)=p_\omega$.
Thus $\one{1}(\pi(k))=\pi^{**}(p_\omega)=P_\xi$, and the spectral theorem gives the
asserted strong limit.
\end{proof}

For a unit vector $\eta$ in an irreducible representation $\pi$, let $k_\eta$ be a
peak element as in Lemma~\ref{lem:peak} for its vector state. Since $\eta$ is cyclic,
$(\pi,H,\eta)$ is a GNS triple for this state.

For the matrix calculations in Section~\ref{sec:2alg} we shall need an orthonormal
eigenbasis with distinct eigenvalues in a prescribed irreducible representation.
We can arrange this while retaining the peak property.

\begin{lemma}\label{lem:peak-basis}
Let $\omega$ be a pure state of $A$ with GNS triple $(\pi,H,\xi)$.
There is a positive contraction $k\in A$ such that $\omega$ is the unique
state taking value $1$ at $k$, and $\pi(k)$ has a complete orthonormal
eigenbasis containing $\xi$, with pairwise distinct eigenvalues.
In particular, $k^m\to p_\omega$ weak$^*$.
\end{lemma}
\begin{proof}
Choose a peak element $k_0$ for $\omega$ by Lemma~\ref{lem:peak} and put $h_0=1-k_0$.
Then $\pi(h_0)\xi=0$ and $\omega$ is the only state vanishing at $h_0$.
Adding a positive element whose image under $\pi$ annihilates $\xi$ preserves this uniqueness.
To keep the perturbations positive, we approximate from above at each step.

Start with $h=h_0$ and $F=\C\xi$. At each stage $F$ is spanned by the finitely many
orthonormal eigenvectors of $T=\pi(h)$ chosen so far, with distinct eigenvalues.
Given $\eta\in H$ and $\varepsilon>0$, put $\zeta=(1-P_F)\eta$.
If $\zeta=0$ there is nothing to do. Otherwise choose a finite spectral step operator
\[
 S=\sum_j\lambda_j P_j,\qquad
 0\le S-T|_{F^\perp}\le(\varepsilon/2)I_{F^\perp},
\]
with distinct positive $\lambda_j$ avoiding the old eigenvalues.
Indeed, partition the spectrum of $T|_{F^\perp}$ into intervals of length less than
$\varepsilon/4$ and choose each $\lambda_j$ just above the corresponding right endpoint.
Set
\[
 E=F\oplus\Span\{P_j\zeta:j\},\qquad D=0|_F\oplus(S-T|_{F^\perp}).
\]
Since $D\ge0$ and $\|D\|\le\varepsilon/2$, the positive form of Kadison transitivity
from Section~\ref{sec:prelim} gives $y\in A_+$ with $\pi(y)|_E=D|_E$ and
$\|y\|<\varepsilon$.

Thus $\pi(h+y)$ retains the old eigenvectors and eigenvalues, and each nonzero
$P_j\zeta$ is an eigenvector at $\lambda_j$. After normalization these vectors
extend the chosen family to an orthonormal basis of $E$, and $\eta\in E$.
Replace $(h,F)$ by $(h+y,E)$ and repeat along a dense sequence in $H$ with summable errors.

The norm limit $h_\infty\ge h_0$ satisfies $\pi(h_\infty)\xi=0$, and the retained
eigenvectors form a complete orthonormal eigenbasis with distinct eigenvalues.
Every state vanishing at $h_\infty$ vanishes at $h_0$ and hence equals $\omega$.
Set $k=1-h_\infty/(1+\|h_\infty\|)$. By the spectral theorem, $k^m$ converges
weak$^*$ to $\one{1}(k)$, which equals $p_\omega$ by uniqueness of the maximizing state.
\end{proof}

\section{2-local rigidity and the action on atomic summands}\label{sec:2alg}

To prove Theorem~\ref{main:C}, we normalize the 2-local map at two self-adjoint
elements $h$ and $b$. Witnesses fixing $h$ preserve the pure states of
Corollary~\ref{cor:states}, so the GNS quotient gives a similarity at each point.
In each representation, we use an eigenbasis and rank-one tests to find a single
similarity valid at every point. Cyclicity for the image of $b$ then forces
the implementing operator to be scalar.

\subsection{Similarities on the GNS space}
\begin{lemma}\label{lem:gns}
Let $C$ be a separable unital $C^*$-algebra, $\pi:C\to B(H)$ a nonzero irreducible
representation and $u\in H$ a unit vector. Suppose $\beta\in\Autalg(C)$ and
$\pi(\beta(k_u))v=v$ for some nonzero $v\in H$. Then
$\pi\circ\beta=\Ad(V)\circ\pi$ for a bounded invertible $V$ on $H$ with $Vu=v$.
If $\beta$ preserves the vector state of $u$, we may take $v=u$.
\end{lemma}
\begin{proof}
Write $\omega$ for the vector state of $u$. By Lemma~\ref{lem:peak},
\[
 L_\omega=\{a:\pi(a)u=0\}=\overline{C(1-k_u)}.
\]
Since $\pi(\beta(1-k_u))v=0$ and $\beta$ is bounded by Gardner's theorem,
$\pi(\beta(a))v=0$ for every $a\in L_\omega$. Thus we can define
\[
 V\pi(a)u=\pi(\beta(a))v\qquad(a\in C).
\]
By Kadison transitivity, $a+L_\omega\mapsto\pi(a)u$ is a bounded bijection
from the Banach space $C/L_\omega$ onto $H$. Its inverse is bounded, so
composing it with the bounded map $a+L_\omega\mapsto\pi(\beta(a))v$ gives
a bounded $V$. It is onto since $\beta(C)=C$ and $\pi(C)v=H$.
Replacing $a$ by $xa$ gives
$V\pi(x)=\pi(\beta(x))V$. Hence $\ker V$ is invariant under $\pi(C)$ and
must be zero by irreducibility, since $Vu=v\ne0$. The bounded inverse theorem
now gives the conclusion.

Finally, $a\in L_\omega$ exactly when $\omega(ca)=0$ for all $c\in C$,
as is seen by taking $c=a^*$ for the converse. If $\omega\circ\beta=\omega$,
then $\omega(\beta(c)\beta(a))=\omega(ca)$ for all $a,c$. Surjectivity of
$\beta$ gives $\beta(L_\omega)=L_\omega$. In particular,
$\beta(1-k_u)\in L_\omega$, so $\pi(\beta(k_u))u=u$.
\end{proof}

\subsection{From pointwise similarity to a single similarity}
\begin{lemma}\label{lem:spatialmap}
Let $C$ be a separable unital $C^*$-algebra and $\pi:C\to B(H)$ a nonzero irreducible
representation. Let $T:C\to C$ be a 2-local algebra automorphism.
Suppose that $\pi(T(y))$ is similar to $\pi(y)$ for every $y\in C$.
Then there is a single bounded invertible operator $S$ on $H$ such that
\begin{equation}\label{eq:spatialmap}
 \pi(T(x))=S\pi(x)S^{-1}\qquad(x\in C).
\end{equation}
\end{lemma}
\begin{proof}
We shall compare each rank-one test with two elements of $C$ in turn.
The image of the first under $\pi$ has an orthonormal eigenbasis with distinct
eigenvalues. In this basis the operators commuting with it are diagonal, so
conjugation can still rescale the off-diagonal matrix units. The powers of the
second element in this representation converge strongly to a rank-one projection
with no zero matrix entries. Pairing with this projection under the trace
detects every such rescaling.

\step{Step 1. Rank-one tests and their witnesses}
A rank-one idempotent $p$ on $H$ need not belong to $\pi(C)$. We construct
$a_p\in C$ such that $\pi(a_p)^m\to p$ strongly. Let $u$ be a unit vector spanning
$\ran p$ and let $P_u$ be the orthogonal projection onto $\C u$. Since
$P_up=p$ and $pP_u=P_u$, the operator $N=P_u-p$ satisfies
\[
 N^2=0,\qquad (I+N)P_u(I-N)=p.
\]
For $E=\ran p+\ran p^*$ take $c=s_E(N|_E)$ as in Lemma~\ref{lem:matrix-lift}
and put $w=\exp c$. Then $E$ reduces $\pi(w)$ and $\pi(w)|_E=(I+N)|_E$.
Both $p$ and $P_u$ vanish on $E^\perp$, so $\pi(w)P_u\pi(w)^{-1}=p$.
With the peak element $k_u$ from Lemma~\ref{lem:peak}, set
\[
 a_p=w k_u w^{-1},\qquad
 \pi(a_p)^m\xrightarrow{\mathrm{SOT}}\pi(w)P_u\pi(w)^{-1}=p .
\]
Fix one such test for each $p$. For an orthogonal projection $P_u$ we may take
$w=1$ and $a_{P_u}=k_u$.

If $\alpha\in\Autalg(C)$ satisfies $\alpha(a_p)=T(a_p)$, then
$\pi(\alpha(a_p))$ is similar to $\pi(a_p)$ by hypothesis. Since $a_p$ is
conjugate to $k_u$, it follows that $\pi(\alpha(k_u))$ is similar to
$\pi(k_u)$ and hence has eigenvalue $1$. Lemma~\ref{lem:gns} gives
$\pi\circ\alpha=\Ad(L)\circ\pi$ for some bounded invertible $L$ on $H$.

\step{Step 2. Choosing the two elements}
Apply Lemma~\ref{lem:peak-basis} to the vector state of any unit vector in $H$.
Since this vector is cyclic for $\pi(C)$, we obtain $d\in C_+$ such that
$D=\pi(d)$ has a complete orthonormal eigenbasis $(u_i)_{i\in J}$ with pairwise
distinct eigenvalues. The index set $J$ is finite or countably infinite.
Write $E_{ij}z=\ip{z}{u_j}u_i$. Choose a unit vector
$\eta_0=\sum_{i\in J}r_i u_i$ with every $r_i>0$, and put $R=P_{\eta_0}$.

For $R$ take $a_R=k_{\eta_0}$. Choose a witness for $(d,a_R)$ and let $S$
implement it in $\pi$ as in Step~1.
Set $\Psi(x)=S^{-1}\pi(T(x))S$. Then $\Psi(d)=D$ and $\Psi(a_R)=\pi(a_R)$.
For any rank-one idempotent $p$ and any $x\in C$, let $L$ implement a witness
for $(a_p,x)$ and put $W=S^{-1}L$. Since $\Psi(a_p)^m=W\pi(a_p)^mW^{-1}$,
we obtain
\begin{equation}\label{eq:test}
 F_p:=\operatorname*{SOT-lim}_{m\to\infty}\Psi(a_p)^m=WpW^{-1},
 \qquad \Psi(x)=W\pi(x)W^{-1}.
\end{equation}
In particular, $F_R=R$. For each $p$, the fixed test $a_p$ and the normalization
$S$ determine $F_p$ independently of $x$. Although $W$ may change with the pair,
it disappears from the trace pairing. For rank-one idempotents $p,q$ and $x\in C$,
\[
 \Tr(F_pF_q)=\Tr(pq),\qquad
 \Tr(F_p\Psi(x))=\Tr(p\pi(x)).
\]
Indeed, take $x=a_q$ in \eqref{eq:test} and pass to the strong limit of the powers
of $\Psi(a_q)$. This gives $F_q=WqW^{-1}$ with the same $W$ as for $F_p$.
The first identity follows by similarity invariance of the trace on finite-rank
operators. The second follows in the same way directly from \eqref{eq:test}.

\step{Step 3. Comparing the tests with $d$ and $a_R$}
We use $E_{ii}$ for each $i$. For $i\ne j$ the matrix unit $E_{ij}$ has square
zero, so we add $E_{ii}$ to obtain the rank-one idempotent
$p_{ij}=E_{ii}+E_{ij}$ with a single off-diagonal entry.
Taking $x=d$ in \eqref{eq:test} gives $WD=DW$. Each eigenspace of $D$ is a
line, so $Wu_i=w_i u_i$ with $w_i\ne0$ and $WE_{ij}W^{-1}=(w_i/w_j)E_{ij}$.
Consequently
\[
 F_{E_{ii}}=E_{ii},\qquad F_{p_{ij}}=E_{ii}+c_{ij}E_{ij}\quad(i\ne j).
\]
To determine $c_{ij}$, take $p=p_{ij}$ and $q=R$ in the first trace identity.
Since $F_R=R$,
\[
 0=\Tr\big((F_{p_{ij}}-p_{ij})R\big)
   =(c_{ij}-1)\Tr(E_{ij}R)=(c_{ij}-1)r_i r_j.
\]
Every $r_i$ is positive, so $F_{p_{ij}}=p_{ij}$ for all $i\ne j$.

\step{Step 4. Recovering the matrix coefficients}
Fix $x\in C$ and put $X=\Psi(x)-\pi(x)$, with $X_{ij}=\ip{Xu_j}{u_i}$.
The second trace identity gives $\Tr(pX)=0$ for $p=E_{ii}$ and $p=p_{ij}$.
The first choice gives $X_{ii}=0$. Subtracting the two trace equalities gives
\[
 0=\Tr\big((p_{ij}-E_{ii})X\big)=\Tr(E_{ij}X)=X_{ji}\qquad(i\ne j).
\]
Thus $\Psi(x)=\pi(x)$ for every $x\in C$, proving \eqref{eq:spatialmap} with
the same $S$ throughout.
\end{proof}

\subsection{The general 2-local rigidity theorem}
\begin{theorem}\label{thm:2alg}
Let $A$ be a separable $C^*$-algebra. Every 2-local algebra automorphism
$\Delta:A\to A$ is an algebra automorphism. In particular,
\[
 \LocAutalg(A)=\Autalg(A).
\]
Both $\Delta$ and $\Delta^{-1}$ are completely bounded.
\end{theorem}
\begin{proof}
Suppose first that $A$ is nonzero and unital. Choose $h$ and the pure states
$\omega_n$ of Corollary~\ref{cor:states}, with jointly faithful GNS
representations $(\pi_n,H_n,\xi_n)$. By Lemma~\ref{lem:cyclic} choose a single
$b=b^*\in A$ for which every $\xi_n$ is cyclic for $\pi_n(b)$.
Choose a witness $\alpha$ for $\Delta$ at $(h,b)$. Then
\[
 T=\alpha^{-1}\circ\Delta
\]
is a 2-local algebra automorphism fixing both $h$ and $b$.

For $y\in A$ let $\beta_y$ be a witness for $T$ at $(h,y)$.
Since $\beta_y(h)=h$, Corollary~\ref{cor:states} gives
$\omega_n\circ\beta_y=\omega_n$ for every $n$. Fix $n$ and write
$(\pi,H,\xi)=(\pi_n,H_n,\xi_n)$. By Lemma~\ref{lem:gns}, for each $y$
there is a bounded invertible $V_y$ on $H$ with
\[
 V_y\xi=\xi,\qquad
 \pi(T(y))=\pi(\beta_y(y))=V_y\pi(y)V_y^{-1}.
\]
Lemma~\ref{lem:spatialmap} now gives a single invertible $S$ such that
$\pi(T(x))=S\pi(x)S^{-1}$ for all $x\in A$.

Take $y=k_\xi$ in the pointwise formula. Since $V_y\xi=\xi$, we obtain
$\pi(T(k_\xi))\xi=\xi$ and hence $\pi(k_\xi)S^{-1}\xi=S^{-1}\xi$.
By Lemma~\ref{lem:peak} the $1$-eigenspace of $\pi(k_\xi)$ is $\C\xi$.
Thus $S\xi=\lambda\xi$ for some $\lambda\ne0$. Since $T(b)=b$, the operator
$S$ commutes with $\pi(b)$, and hence
\[
 S f(\pi(b))\xi=\lambda f(\pi(b))\xi\qquad(f\in\C[z]).
\]
Cyclicity gives $S=\lambda I_H$. Hence $\pi_n\circ T=\pi_n$ for every $n$.
Joint faithfulness gives $T=\id_A$, whence $\Delta=\alpha$.

If $A$ is nonunital, set $\widetilde\Delta(a+\lambda1)=\Delta(a)+\lambda1$
on $\widetilde A$. Each witness for $(a,b)$ extends unitally to a witness
for $(a+\lambda1,b+\mu1)$. Thus $\widetilde\Delta$ is an algebra automorphism
by the unital case. It preserves the scalar quotient, so it maps the kernel
$A$ onto itself. Thus $\Delta\in\Autalg(A)$. The case $A=0$ is immediate.

Finally, Gardner's theorem \cite[Theorem~2.3]{Pitts} applied to the algebra
automorphisms $\Delta$ and $\Delta^{-1}$ gives their complete boundedness.
\end{proof}

\begin{corollary}\label{cor:2aut}
Every 2-local $*$-automorphism of a separable $C^*$-algebra is a $*$-automorphism.
Equivalently, $\LocAut(A)=\Aut(A)$.
\end{corollary}
\begin{proof}
By Theorem~\ref{thm:2alg}, a 2-local $*$-automorphism $\Delta$ is an algebra automorphism.
A common $*$-automorphism witness for $(x,x^*)$ gives $\Delta(x^*)=\Delta(x)^*$ for every $x$.
\end{proof}

\subsection{Jordan maps on atomic summands}\label{atomic}
In Section~\ref{sec:local} we will need a similarity in each selected representation
before we know that the multiplicative map is onto. We use the peak element of
Lemma~\ref{lem:peak-basis} again, this time to study the action on an atomic summand.
We treat Jordan maps so that the results also apply in Sections~\ref{sec:corners}
and~\ref{sec:jordan}.

For the next lemma $A$ is a nonzero separable unital $C^*$-algebra.
We use the identification $z_\pi A^{**}\simeq B(H_\pi)$ from Section~\ref{sec:auto},
under which $z_\pi a$ corresponds to $\pi(a)$.

\begin{lemma}\label{lem:local-spatial}
Let $U$ be as in Lemma~\ref{lem:central}. Suppose $U^{**}(p_\omega)=p_\omega$ for a pure state
$\omega$ with GNS representation $\pi$. Then
\begin{equation}\label{factor}
 U^{**}(z_\pi)=z_\pi,\qquad
 z_\pi U^{**}(x)=V_\pi(z_\pi x)\qquad (x\in A^{**}),
\end{equation}
where $V_\pi$ is a normal algebra automorphism or anti-automorphism of $z_\pi A^{**}$.
If $U$ is multiplicative, there is a bounded invertible $S$ on $H_\pi$ with
\[
 \pi(U(a))=S\pi(a)S^{-1}\qquad(a\in A).
\]
\end{lemma}
\begin{proof}
Write $p=p_\omega$ and $z=z_\pi$. Choose $k$ as in Lemma~\ref{lem:peak-basis} so that $k^r\to p$
weak$^*$ and $K=\pi(k)$ has a complete orthonormal eigenbasis with distinct eigenvalues $\lambda_j$.
We identify $K$ with $zk\in zA^{**}$.
Choose a witness $\beta$ at $k$ for $U$. Taking powers and passing to the limit gives
$\beta^{**}(p)=U^{**}(p)=p$. Hence $\beta^{**}(z)=z$, since an algebra automorphism permutes central
projections and $z$ is the least one dominating $p$. Put $L=\beta^{-1}\circ U$.
Then $L$ fixes $k$ and $L^{**}$ fixes $p$.

Use matrix units for this eigenbasis with $e_{11}=p$. If $j\ne 1$, put $w=e_{j1}+e_{1j}$.
The triple identity gives
\[
 Q=L^{**}(e_{jj})=L^{**}(wpw)=L^{**}(w)pL^{**}(w)\in z A^{**}.
\]
This inclusion is immediate for $j=1$. By injectivity and preservation of squares $Q$ is a nonzero
idempotent. The Jordan product with $k$ gives
\[
 KQ+QK=2\lambda_j Q.
\]
Multiply this equality on the left by $Q$ and separately on the right by $Q$.
Subtraction gives $QK=KQ$, and substitution gives $KQ=QK=\lambda_j Q$.
Thus $e_{jj}Q=Q=Q e_{jj}$, since the eigenspace of $K$ is one-dimensional and $K$ is self-adjoint.
As $Q$ is a nonzero idempotent, $Q=e_{jj}$.
Weak$^*$ sums give $L^{**}(z)=z$, so $L^{**}(zx)=zL^{**}(x)$.

We prove surjectivity on this factor by passing through finite corners.
For a finite set $F$ of indices put $e_F=\sum_{j\in F}e_{jj}$.
Since $L^{**}$ fixes $e_F$, the triple identity shows that $L^{**}$ maps $e_F A^{**}e_F$ into itself.
The restriction is injective and hence onto this finite-dimensional corner. Moreover,
\[
 L^{**}(zA^{**})=zA^{**}\cap\ran L^{**}
\]
by the identity for $zx$ above. This range is weak$^*$ closed and contains all finite matrices in the
chosen basis. These matrices are weak$^*$ dense, so $L^{**}$ maps the factor onto itself.
By Herstein's theorem \cite{HersteinJordan}, a Jordan epimorphism onto a prime complex algebra is
multiplicative or anti-multiplicative. This applies to the factor $B(H_\pi)$.

Composing with $\beta^{**}$ proves \eqref{factor}.
If $U$ is multiplicative, $V_\pi$ is an algebra automorphism of $B(H_\pi)$ fixing
$p=P_\xi$, where $\xi$ is the GNS vector of $\omega$. Under the isometric identification
\[
 B(H_\pi)p\longrightarrow H_\pi,\qquad xp\longmapsto x\xi,
\]
the restriction of $V_\pi$ to this left ideal corresponds to the bounded invertible
operator $S$ given by $S(x\xi)=V_\pi(x)\xi$. Multiplicativity yields
$Sx=V_\pi(x)S$ for every $x\in B(H_\pi)$, so \eqref{factor} gives the asserted similarity.
\end{proof}

\begin{lemma}\label{atom}
Let $D$ be a nonzero separable $C^*$-algebra and $U:D\to D$ a bounded Jordan map.
Suppose that for each $h=h^*\in D$ we have $U(h)=\beta_h(h)$ for some $\beta_h\in\Autalg(D)$.
There are $\delta\in\Autalg(D)$ and a jointly faithful family of irreducible representations $\pi$ of
$D$ such that $S=\delta^{-1}\circ U$ satisfies \eqref{factor} in place of $U$ for every selected
$\pi$. In particular $S\circ S$ is multiplicative.
\end{lemma}
\begin{proof}
First suppose $D$ is unital. Apply Lemma~\ref{lem:ideal-states} with the whole algebra as both the
hereditary subalgebra and the ideal, with no additional essential ideals.
For the resulting $d$ take $\delta=\beta_d$. Then $S$ satisfies the hypotheses of
Lemma~\ref{lem:central} and fixes $d$. By Lemma~\ref{lem:ideal-states}(2), $S^{**}$ fixes the selected
pure-state supports. Lemma~\ref{lem:local-spatial} now gives \eqref{factor} in each of the selected
representations.

If $D$ is nonunital, extend $U$ as in \eqref{eq:unit}.
This extension is bounded and Jordan, and at each self-adjoint element one can choose the unital
extension of a witness on $D$. In particular the normalizing automorphism preserves $D$.
Discard the representations vanishing on $D$ and restrict the others to $D$.
They are irreducible and jointly faithful there, with the same atomic summands.
Finally $\pi S^2=V_\pi^2\pi$ is multiplicative for each selected $\pi$, since the two applications of
$V_\pi$ have the same multiplication rule. Joint faithfulness proves the last assertion.
\end{proof}

\begin{example}\label{ex:normalize}
The normalization in Lemma~\ref{atom} is essential. On $M_2(\C)\oplus M_2(\C)$ the map
$T(x,y)=(y^{\mathrm t},x)$ satisfies \eqref{eq:pointwise} since each matrix is similar to its
transpose. Yet $T^2(x,y)=(x^{\mathrm t},y^{\mathrm t})$. If $\delta$ interchanges the summands,
then $\delta^{-1}T(x,y)=(x,y^{\mathrm t})$, so $(\delta^{-1}T)^2=\id$.
\end{example}

\section{Local algebra automorphisms in the multiplicative case}\label{sec:local}
We turn to the one-point problem. The following surjectivity theorem will be applied in
Section~\ref{sec:jordan} to the second iterate of a normalized Jordan map.
\begin{theorem}\label{thm:localalg}
Let $A$ be a separable $C^*$-algebra and let $\Phi:A\to A$ be a complex-linear multiplicative map.
If for every $a\in A$ there exists $\alpha_a\in\Autalg(A)$ with $\Phi(a)=\alpha_a(a)$,
then $\Phi\in\Autalg(A)$.
\end{theorem}

The following consequence answers Mori's Question~4.11 \cite{Mori}.
\begin{corollary}\label{cor:localend}
Let $A$ be a separable $C^*$-algebra and let $\Phi:A\to A$ be an algebra endomorphism.
If for every $a\in A$ there exists $\alpha_a\in\Aut(A)$ with $\Phi(a)=\alpha_a(a)$,
then $\Phi\in\Aut(A)$.
\end{corollary}
\begin{proof}
Since $\Aut(A)\subseteq\Autalg(A)$, Theorem~\ref{thm:localalg} gives bijectivity.
For $x=x^*$ the witness at $x$ gives $\Phi(x)=\Phi(x)^*$.
Writing $a=x+iy$ with $x,y\in A_{\sa}$ and using complex linearity gives $\Phi(a^*)=\Phi(a)^*$.
\end{proof}

Until the proof of Theorem~\ref{thm:localalg}, assume that $A$ and $\Phi$ satisfy its hypotheses and
that $A$ is nonzero and unital. Our aim is to find a nonzero ideal $J$ such that $\Phi(J)=J$ and
$\alpha(J)=J$ for all $\alpha\in\Autalg(A)$. If the largest such ideal $M$ were proper,
applying this construction in $A/M$ and taking the inverse image would give a strictly larger ideal
with the same properties.

For $g\in A$, the map $T=\alpha_g^{-1}\circ\Phi$ fixes $g$ and satisfies \eqref{eq:pointwise}
with witnesses $\alpha_g^{-1}\circ\alpha_a$. We must choose the same $g$ for two purposes.
Fixing $g$ will force $T^{**}$ to fix certain pure-state supports, so that $T$ acts by
similarities in the corresponding representations $\pi_n$. The geometry of the eigenspaces of
$\pi_n(g)$ will then force the implementing operators to act as scalars on prescribed
subspaces. Proposition~\ref{prop:orthogonal-ideal} gives the construction.

\subsection{Common witnesses and automatic continuity}
A witness fixing $h+ik$ need not fix $h$ and $k$ separately, even for self-adjoint $h,k$.
The next lemma identifies a case where one witness controls both elements.
We shall also use it in Section~\ref{sec:corners}, before multiplicativity or boundedness has been
established.

For $\alpha\in\Autalg(A)$, $h=h^*$ and $v=\alpha(h)$, boundedness of $\alpha$ gives
$\sup_{t\in\R}\|e^{itv}\|\leq\|\alpha\|$.

\begin{lemma}\label{common}
\leavevmode
\begin{enumerate}
\item If $\sup_{t\in\R}\|e^{itv}\|<\infty$ and $[v,[v,w]]=0$, then $[v,w]=0$.
\item Let $T\colon A\to A$ be complex-linear and satisfy \eqref{eq:pointwise}.
Suppose $h,k$ are commuting self-adjoint elements of $A$.
If $T(h)$ and $T(k)$ commute, then \emph{every} witness $\alpha$ at $h+ik$ satisfies
\[
 T(h)=\alpha(h),\qquad T(k)=\alpha(k).
\]
\end{enumerate}
\end{lemma}
\begin{proof}
For (1), $e^{itv}we^{-itv}=w+it[v,w]$ is uniformly bounded for real $t$.
For (2), put $X=\alpha^{-1}T(h)$ and $Z=\alpha^{-1}T(k)$. Then
\[
 [X,Z]=0,\qquad X+iZ=h+ik.
\]
Consider the entire function $G(z)=e^{zX}e^{-zh}$. For real $s$ we have
\[
 e^{sX}e^{-sh}
 =e^{-isZ}e^{s(X+iZ)}e^{-s(h+ik)}e^{isk}
 =e^{-isZ}e^{isk}.
\]
Hence $G(s+it)=e^{itX}e^{-isZ}e^{isk}e^{-ith}$. All four factors are uniformly
bounded for real $s,t$, since $X$ and $Z$ are automorphic images of self-adjoint elements.
Applying Liouville's theorem after composition with each continuous linear functional
gives $G'(0)=X-h=0$, and hence $Z=k$.
\end{proof}

It follows that a Jordan map $L:B\to A$ for which $\sup_{t\in\R}\|e^{itL(h)}\|<\infty$ for every $h\in
B_+$ is multiplicative on every abelian $C^*$-subalgebra of $B$.
For commuting positive $h,k$, applying $L$ to $h\circ(h\circ k)=h^2\circ k$ gives
$[L(h),[L(h),L(k)]]=0$. Part (1) gives commutation, hence multiplicativity on such pairs.
The positive cone spans the subalgebra over $\C$.

\begin{lemma}\label{lem:local-bounded}
Let $T:A\to A$ be an algebra endomorphism satisfying \eqref{eq:pointwise}.
Then $T$ is unital and bounded, $\|a\|\le\|T\|\|T(a)\|$ for all $a\in A$, and $T^{**}$ is an injective
algebra homomorphism satisfying \eqref{eq:ideal-support}.
\end{lemma}
\begin{proof}
Testing $1$ gives unitality. Fix $h=h^*$ and a witness $\beta$ at $h$.
For any self-adjoint $k\in C^*(1,h)$ we have $[T(h),T(k)]=0$ by multiplicativity.
By Lemma~\ref{common}(2) a witness $\alpha$ at $h+ik$ agrees with $T$ at both $h$ and $k$.
The bounded automorphisms $\alpha,\beta$ agree at $h$ and hence on $C^*(1,h)$ by polynomial
approximation. Thus $T(k)=\beta(k)$.

By complex linearity $T=\beta$ on $C^*(1,h)$. Thus for every $\varphi\in A^*$ the linear
functional $\varphi\circ T$ is continuous on $C^*(h)$ for each $h=h^*$.
Cuntz's criterion \cite[Theorem~1.3]{Cuntz} gives continuity of $\varphi\circ T$ on $A$
without requiring a uniform bound on these restrictions.
The closed graph theorem gives boundedness of $T$. Since a witness at $a^*a$ preserves its spectrum,
\[
 \|a\|^2=r(T(a^*a))\le \|T(a^*)\|\,\|T(a)\|
                  \le \|T\|\,\|a\|\,\|T(a)\|.
\]
Hence $\|a\|\le\|T\|\|T(a)\|$. Lemma~\ref{lem:central} gives injectivity of $T^{**}$ and
\eqref{eq:ideal-support}. Separate weak$^*$ continuity extends multiplicativity to $T^{**}$.
\end{proof}

\subsection{Surjectivity on an ideal}
The next lemma reduces surjectivity on $I$ to the action of the implementing
operators on the ranges of a single positive generator of $I$.

\begin{lemma}\label{lem:ideal-onto}
Let $T$ be as in Lemma~\ref{lem:local-bounded}. Suppose that $I=\I(f)$ for $f\in A_+$,
$T(I)\subseteq I$, and $T^{**}(z_I)=z_I$. Assume that a family $(\pi_n)$
jointly faithful on $I$ admits bounded invertibles $S_n$ with
\begin{equation}
  \pi_n(T(a))=S_n\pi_n(a)S_n^{-1}\quad(a\in A),\qquad
  S_n\pi_n(f)=\mu_n\pi_n(f),\quad \mu_n\ne0 .\label{eq:ideal-similarities}
\end{equation}
Then $T(I)=I$.
\end{lemma}
\begin{proof}
Put $B=T(I)$, which is norm closed by Lemma~\ref{lem:local-bounded}.
The generator $f$ of $I$ gives $B=\overline{\Span\,T(A)T(f)T(A)}$.
Since $T(A)BT(A)\subseteq B$, we can prove $BAB\subseteq B$ by finding
a preimage in $I$ of each $T(f)aT(f)$, $a\in A$.

Rescale each $S_n$ so that $\mu_n=1$. Fix $n$ and write $\pi=\pi_n$, $S=S_n$,
$F=\pi(f)$ and $F'=\pi(T(f))$. Since $SF=F$, we have $F'=FS^{-1}$, so
$S^{-1}F'=F'$ and $F'S=F$. Thus
\[
 S^{-1}\pi(T(f)aT(f))S
    =(S^{-1}F')\pi(a)(F'S)=F'\pi(a)F=\pi(T(f)af).
\]
By \eqref{eq:ideal-similarities}, $T(f)aT(f)$ and $T(T(f)af)$ have the same image
under every $\pi_n$. Both belong to $I$ since $T(I)\subseteq I$.
Joint faithfulness on $I$ gives
\[
 T(f)aT(f)=T\big(T(f)af\big)\in B .
\]

Let $W$ be the weak$^*$ closure of $B$ in $A^{**}$. Taking weak$^*$ limits in
$BAB\subseteq B$ one outer factor at a time gives $WAW\subseteq W$.
For an approximate identity $(e_i)$ of $I$, we have
$T(e_i)\to T^{**}(z_I)=z_I$ weak$^*$.
Hence every $y\in I$ satisfies $y=z_I y z_I\in W\cap A=B$.
The last equality holds because the relative weak$^*$ topology on $A$ is its weak
topology and $B$ is a norm-closed linear subspace.
\end{proof}

For $f\in A_+$ write $H_n(f)=\overline{\pi_n(f)H_n}$.
We explain how to obtain the two conditions in \eqref{eq:ideal-similarities}.
Take $d$ and $(\pi_n)$ as in Lemma~\ref{lem:ideal-states}.
If $T$ as in Lemma~\ref{lem:local-bounded} fixes $d$, then $T(I)\subseteq I$ and
$\I(T(I))=I$ since $d$ generates $I$. Thus $T^{**}(z_I)=z_I$ by \eqref{eq:ideal-support}.
Lemma~\ref{lem:ideal-states}(2) gives $T^{**}(p_{\omega_n})=p_{\omega_n}$, so
Lemma~\ref{lem:local-spatial} supplies the similarities $S_n$.
It remains to make each $S_n$ act as a scalar on $H_n(f)$ for a positive generator
$f$ of $I$.

\begin{proposition}\label{prop:rank-one-ideal}
If $0\ne f\in A_+$ has rank at most one in every irreducible representation
of $A$, then $\Phi(\I(f))$ is an ideal.
\end{proposition}
\begin{proof}
Take $D=\her(f)$ in Lemma~\ref{lem:ideal-states}, with no additional essential ideals,
and put $I=\I(f)$. Choose a witness $\alpha_d$ at $d$ and set $T=\alpha_d^{-1}\circ\Phi$.
Then $T(d)=d$. Since $d\in\overline{fAf}$, we have $0\ne H_n(d)\subseteq H_n(f)$.
The rank hypothesis implies that both spaces are the same line.
As $S_n$ commutes with $\pi_n(d)$, it preserves this line and acts on it by a nonzero scalar.
Lemma~\ref{lem:ideal-onto} yields $T(I)=I$ and $\Phi(I)=\alpha_d(I)$.
\end{proof}

\subsection{Prescribing invariant lines with one element}
In Proposition~\ref{prop:rank-one-ideal} the space $H_n(f)$ is itself a line.
In higher dimension we shall approximate a dense family of lines in $H_n(f)$
by one-dimensional eigenspaces of a single operator $\pi_n(g)$.

\begin{proposition}\label{prop:orthogonal-ideal}
Suppose $d_0,f,c_1,c_2,\ldots$ are pairwise orthogonal nonzero positive
elements of $A$ such that $\I(d_0)=\I(f)=I$ and each $E_k=\I(c_k)$ is
essential in $I$. Then $\Phi(I)$ is an ideal.
\end{proposition}
\begin{proof}
Apply Lemma~\ref{lem:ideal-states} to $D=\her(d_0)$ and the ideals $E_k$.
This gives $d\in D_+$ generating $I$ and irreducible representations $\pi_n$
jointly faithful on $I$. Since $\pi_n(I)\ne0$ and $\pi_n(E_k)\ne0$, we have
$\pi_n(f)\ne0$ and $\pi_n(c_k)\ne0$ for all $n,k$.

\step{The two-dimensional model}
Fix a unit vector $u\in H_n(f)$. We shall arrange that $G=\pi_n(g)$ vanishes
on $H_n(f)$. An operator $S$ commuting with $G$ preserves $\ker G$ but may
move $\C u$ within it. How can we force $S$ to preserve this particular line?
Take an auxiliary unit vector $v\perp H_n(f)$. For $t,\lambda>0$ prescribe
the action of $G$ on the plane with ordered basis $(u,v)$ by
\[
 \left.G\right|_{\Span\{u,v\}}=
 \begin{pmatrix}0&t\\0&-\lambda\end{pmatrix},
 \qquad
 G\Big(u-\frac{\lambda}{t}v\Big)
   =-\lambda\Big(u-\frac{\lambda}{t}v\Big).
\]
If the eigenspace for $-\lambda$ is one-dimensional in the \emph{whole} space
$H_n$, then $S$ preserves the line $\C(u-(\lambda/t)v)$.
The angle this line makes with $\C u$ has tangent $\lambda/t$.
For a normal operator the two eigenlines would be orthogonal.
Here we can make the angle arbitrarily small, even for small $t$, by choosing
$\lambda$ small enough. Thus we can recover $\C u$ as a limit of invariant lines.

We realize these planes simultaneously by taking
\begin{equation}
 b=\sum_{k\ge1}\lambda_k e_k,\qquad x=\sum_{k\ge1}x_k,\qquad
 h=d^{1/2}-b,\qquad g=h+x . \label{eq:local-element}
\end{equation}
At each step we choose a positive contraction $e_k\in\her(c_k)$ so that
$-\lambda_k$ is an eigenvalue of $h$ in the chosen representation.
The term $x_k\in fAe_k$ supplies the off-diagonal entry. We use $d^{1/2}$
in \eqref{eq:local-element} so that multiplying $g$ by the positive part of $h$
recovers $d$.

\step{Choosing the directions and the two parameters}
For each $n$ take unit vectors $(u_{nj})_j$ in the range of $\pi_n(f)$, dense
in the unit sphere of $H_n(f)$. Enumerate the pairs $(n,j)$ as $(n_k,j_k)$,
repeating each pair infinitely often. For a fixed pair the planes all share
the line $\C u_{nj}$, while their auxiliary vectors will be mutually orthogonal.

At step $k$ write $\pi=\pi_{n_k}$ and $u=u_{n_k j_k}$. We first construct
$e_k$ so that $\pi(e_k)$ has a one-dimensional $1$-eigenspace.
Put $s=\|\pi(c_k)\|>0$ and apply $t\mapsto\min\{1,2t/s\}$ to $c_k$ to obtain
$r_k\in\her(c_k)$. Choose a unit vector $v_k$ in the nonzero spectral subspace
of $\pi(c_k)$ for $(s/2,s]$. Then $v_k\perp H_{n_k}(f)$ and $\pi(r_k)v_k=v_k$.
With the peak element $k_{v_k}$ of Lemma~\ref{lem:peak}, put
\[
 e_k=r_k k_{v_k} r_k\in\her(c_k),\qquad
 0\le e_k\le r_k^2\le1,\qquad \ker(1-\pi(e_k))=\C v_k .
\]
Indeed, $\pi(e_k)v_k=v_k$. If $\pi(e_k)w=w$ for a unit vector $w$, then
$1\le\|\pi(r_k)w\|^2\le1$, so the positive contraction $\pi(r_k)$ fixes $w$.
Thus $\ip{\pi(k_{v_k})w}{w}=1$, so $\pi(k_{v_k})w=w$ and Lemma~\ref{lem:peak}
gives $w\in\C v_k$.

Choose $\eta$ with $\pi(f)\eta=u$ and use Kadison transitivity to find $a_k\in A$
with $\pi(a_k)v_k=\eta$. To ensure norm convergence, first choose $t_k>0$ so that
\[
 x_k=t_k f a_k e_k,\qquad \|x_k\|\le2^{-k},\qquad \pi(x_k)v_k=t_k u .
\]
With $t_k$ fixed, choose $\lambda_k$ outside the point spectra of all
$\lambda_i\pi(e_i)$ for $i<k$, subject to
\[
 0<\lambda_k<\min\{\lambda_{k-1}/2,\,t_k/k\},\qquad \lambda_0=1 .
\]
Only countably many values are excluded, since the operators are self-adjoint
on the separable space $H_{n_k}$. The first bound keeps every later term
$\lambda_i\pi(e_i)$ below $\lambda_k$ in norm. The second gives
$\lambda_k/t_k<1/k$, the desired control of the angle.

\step{Recovering $d$ from $g$}
Both series in \eqref{eq:local-element} converge in norm and $g\in I$.
Orthogonality of the hereditary subalgebras generated by $d_0,f,c_1,c_2,\ldots$
and the form of $x_k$ give
\[
 d^{1/2}b=bd^{1/2}=0,\qquad d^{1/2}x=xd^{1/2}=bx=x^2=0 .
\]
In particular $h_+=d^{1/2}$ and $gh_+=d$. To recover this product using
polynomials in $g$ alone, observe that $gx=0$. Thus $g^2=gh$, and induction
gives $g^{m+1}=gh^m$ for $m\ge0$. Equivalently,
\begin{equation}
 gP(g)=gP(h)\qquad(P\in\C[z]). \label{eq:poly-recovery}
\end{equation}
Take polynomials $P_m$ converging uniformly to $t\mapsto t_+$ on a compact real
interval containing $\sigma(h)$. Applying continuous functional calculus to the
self-adjoint element $h$ in \eqref{eq:poly-recovery} gives
\[
 gP_m(g)=gP_m(h)\longrightarrow gh_+=d .
\]
Choose a witness $\alpha_g$ at $g$ and put $T=\alpha_g^{-1}\circ\Phi$.
By Lemma~\ref{lem:local-bounded}, $T$ is bounded and unital. Since it is
multiplicative and fixes $g$, it fixes $d$ as well. We now have the
similarities $S_n$ described after Lemma~\ref{lem:ideal-onto}, and each $S_n$
commutes with $\pi_n(g)$.

\step{From the invariant planes to invariant lines}
Return to step $k$ and write $\pi=\pi_{n_k}$, $u=u_{n_k j_k}$ and $G=\pi(g)$.
Since $gf=0$ and $\pi(e_i)v_k=0$ for $i\ne k$, we have
\[
 Gu=0,\qquad Gv_k=t_k u-\lambda_k v_k .
\]
Thus the restriction of $G$ to $\Span\{u,v_k\}$ is precisely the matrix in the
model. It remains to check that its $-\lambda_k$ eigenline is the entire
eigenspace of $G$ for $-\lambda_k$.

On the mutually orthogonal subspaces $\overline{\pi(e_i)H_{n_k}}$ the operator
$\pi(b)$ acts by $\lambda_i\pi(e_i)$, and it vanishes on their orthogonal
complement. In this representation the earlier terms have no eigenvalue
$\lambda_k$, and the later ones have norm less than $\lambda_k$.
Hence $\ker(\pi(b)-\lambda_k)=\C v_k$. Since $d^{1/2}\ge0$ and $d^{1/2}b=0$,
we also have $\ker(\pi(h)+\lambda_k)=\C v_k$.

Put $H_0=\pi(h)$, $X=\pi(x)$ and $\lambda=\lambda_k$.
As $H_0X=X^2=0$,
\[
 G+\lambda=(H_0+\lambda)(1+X/\lambda),\qquad
 (1+X/\lambda)^{-1}=1-X/\lambda .
\]
The off-diagonal term therefore changes the direction of the eigenspace
while preserving its dimension. Since $Xv_k=t_k u$,
\[
 \ker(G+\lambda)=(1-X/\lambda)\C v_k
                 =\C\big(u-(\lambda_k/t_k)v_k\big).
\]
This line is invariant under $S_{n_k}$.

Fix $n,j$ and take the subsequence with $(n_k,j_k)=(n,j)$.
The \emph{same} operator $S_n$ preserves all the resulting lines, and
$u_{nj}-(\lambda_k/t_k)v_k\to u_{nj}$ since $\lambda_k/t_k<1/k$.
The condition $S_n w\in\C w$ is closed in $w$, as it is equivalent to
$|\ip{S_nw}{w}|^2=\|S_nw\|^2\|w\|^2$.
It follows first for each $u_{nj}$ and then by density and scaling for every
$w\in H_n(f)$. Applying linearity to the sum of two independent vectors shows
that $S_n$ acts on $H_n(f)$ by a single scalar, nonzero by invertibility.
Lemma~\ref{lem:ideal-onto} now gives $T(I)=I$, so $\Phi(I)=\alpha_g(I)$ is an ideal.
\end{proof}

\subsection{A finite matrix construction}
To apply Proposition~\ref{prop:orthogonal-ideal} we shall use three orthogonal
positive generators $d_0,f,c$ of one ideal. We choose $d$ in $\her(d_0)$,
prescribe lines in $H_n(f)$ and choose the $c_k$ in $\her(c)$ to supply the auxiliary vectors.
We give the construction for general $n$ since Sections~\ref{sec:jordan}
and~\ref{class} also use the full matrix form.

\begin{lemma}\label{finite}
Let $D$ be a $C^*$-algebra, possibly nonunital, and let $\xi_1,\ldots,\xi_n$ be orthonormal vectors in
an irreducible representation $\pi$ of $D$, with $n\ge 2$.
There are $b_1,\ldots,b_n\in D$ and $d\in D_+$ such that
\[
 b_i^*b_j=\delta_{ij}d,\qquad b_1=d^{1/2},\qquad \pi(d)\xi_1=\xi_1.
\]
Every representation of dimension less than $n$ annihilates $d$.
There is a copy of $M_n(\her(d))$ in $D$, with $d$ in the first diagonal corner.
The positive elements $b_i b_i^*$ are pairwise orthogonal and each generates the same ideal as $d$.
\end{lemma}
\begin{proof}
By Kadison transitivity \cite{Kadison}, prescribe distinct nonzero real eigenvalues for a self-adjoint
element on these vectors. Disjoint continuous bump functions vanishing at zero give orthogonal
positive contractions $a_i$ acting as the coordinate projections.
By prescribing the self-adjoint real and imaginary parts, choose $u_i$ acting as $e_{i+1,i}$ on the
span of the vectors with the corresponding adjoint action. Set
\[
 t_i=a_{i+1}u_i a_i,\qquad w=t_{n-1}\cdots t_1,\qquad d=w^*w.
\]
To obtain range support under $s(a_i)$ while keeping the absolute value $|w|$, cut the product at the
$i$-th position. For $i<n$ write $w=L_i R_i$ with $L_i=t_{n-1}\cdots t_i$, $R_i=t_{i-1}\cdots t_1$,
omitting the empty product. Set $b_i=|L_i|R_i$ and $b_n=w$.
Then $b_i^*b_i=d$ and $b_i b_i^*\in\her(a_i)$ for all $i$, using $L_i^* L_i\in\her(a_i)$ for $i<n$.
Orthogonality gives $b_i^*b_j=0$ for $i\ne j$. Since $\pi(w)\xi_1=\xi_n$ and $\pi(w)^*\xi_n=\xi_1$,
we have $\pi(d)\xi_1=\xi_1$. The equality $\I(b_i b_i^*)=\I(b_i^*b_i)=\I(d)$ gives the ideal
assertion. If $\rho(d)\ne0$, a vector $\eta$ with $\langle \rho(d)\eta,\eta\rangle>0$ gives $n$
nonzero orthogonal vectors $\rho(b_i)\eta$.

Write $b_i=v_i d^{1/2}$ by polar decomposition in $D^{**}$.
Then $v_i^*v_j=\delta_{ij}s(d)$, $v_1=s(d)$, and
\[
 [y_{ij}]\longmapsto \sum_{i,j}v_i y_{ij}v_j^*
\]
is an injective $*$-homomorphism on $M_n(\her(d))$.
Its values belong to $D$, since each $y_{ij}$ can be approximated by $d^{1/2}D d^{1/2}$ and $v_i
d^{1/2}=b_i\in D$.
\end{proof}

\subsection{Characteristic ideals and passage to quotients}
Call an ideal $J$ of $A$ \emph{characteristic} if $\alpha(J)=J$ for every $\alpha\in\Autalg(A)$.
For every family of ideals $(I_\lambda)$,
\[
 \Phi\Big(\overline{\sum_\lambda I_\lambda}\Big)
   =\overline{\sum_\lambda\Phi(I_\lambda)} .
\]
Indeed, continuity gives inclusion from left to right, and the lower bound in
Lemma~\ref{lem:local-bounded} makes the space on the left closed.

If $J$ is characteristic and $\Phi(J)$ is an ideal, then $\Phi(J)=J$.
The inclusion $\Phi(J)\subseteq J$ follows from \eqref{eq:pointwise}.
For $J\ne0$ choose a strictly positive $a\in J$.
Then $\Phi(a)=\alpha_a(a)$ generates $\alpha_a(J)=J$, giving the reverse inclusion.

\begin{lemma}\label{lem:ideal-splitting}
Suppose that every nonzero hereditary $C^*$-subalgebra of $A$ is noncommutative.
If $D\subseteq A$ is a nonzero hereditary $C^*$-subalgebra generating $I$, then there
are pairwise orthogonal nonzero $c_k\in D_+$ such that each $\I(c_k)$ is essential in $I$.
\end{lemma}
\begin{proof}
It suffices to find two orthogonal positive elements in $D$ generating the same
essential ideal of $I$. We can then keep one and repeat the construction in the
hereditary subalgebra generated by the other. For any $w\in D$ with $w^2=0$,
the elements $w^*w$ and $ww^*$ are orthogonal and both generate $\I(w)$.
We therefore seek such a $w$ for which $\I(w)$ is essential in $I$.

Every nonzero ideal $L$ of $I$ meets $D$ nontrivially by the ideal correspondence
for hereditary subalgebras \cite[Proposition~II.5.3.5]{Blackadar}.
The nonzero hereditary subalgebra $D\cap L$ is noncommutative by hypothesis, so it
contains a nonzero square-zero element \cite[Proposition~II.6.4.14]{Blackadar}.
Choose a maximal family of norm-one square-zero elements $w_j\in D$ whose generated ideals are pairwise
orthogonal. Such a family exists by Zorn's lemma and is at most countable since the positive
contractions $w_j^*w_j$ have norm one and pairwise distance one in the separable algebra $A$.
The closed sum $E$ of these ideals is essential in $I$. Indeed, a nonzero ideal $L$ of $I$
orthogonal to $E$ would supply a further such element in $D\cap L$, contradicting maximality.

Combine the $w_j$ into a single norm-convergent sum $w=\sum_j2^{-j}w_j\in D$.
Orthogonality of the ideals gives $w^2=0$ and $w^*w=\sum_j4^{-j}w_j^*w_j$.
Since $0\le w_j^*w_j\le 4^j w^*w$, the ideal generated by $w^*w$ contains
each $\I(w_j)$ and hence equals $E$. Thus
\[
 c_1=w^*w,\qquad r_1=ww^*,\qquad c_1 r_1=0,\qquad
 \I(c_1)=\I(r_1)=E .
\]

Put $D_1=\her(r_1)$ and $I_1=E$. For $k\ge2$ repeat this splitting in $D_{k-1}$
to obtain orthogonal $c_k,r_k\in (D_{k-1})_+$ generating the same essential ideal
$I_k$ of $I_{k-1}$. Set $D_k=\her(r_k)$. The $D_k$ are nested and $c_k D_k=0$, so the $c_k$ are
pairwise orthogonal. Every nonzero ideal of $I$ meets $I_1$ nontrivially, and
its intersection with $I_1$ meets $I_2$ nontrivially, and so on.
Hence every $I_k$ is essential in $I$.
\end{proof}

\begin{proposition}\label{prop:characteristic}
There exists a nonzero characteristic ideal $J$ of $A$ with $\Phi(J)=J$.
\end{proposition}
\begin{proof}
The local hypothesis is stable under precomposition with algebra automorphisms.
Thus it suffices to find a single nonzero ideal $I$ satisfying the generator
hypotheses of Proposition~\ref{prop:rank-one-ideal} or~\ref{prop:orthogonal-ideal}.
Indeed, for each $\alpha\in\Autalg(A)$, a witness $\beta$ for $\Phi$ at $\alpha(x)$
gives a witness $\beta\circ\alpha$ for $\Phi\circ\alpha$ at $x$.
Applying the same proposition to $\Phi\circ\alpha$ and the original $I$ shows that
$\Phi(\alpha(I))$ is an ideal. The closed sum
\[
 J=\overline{\sum_{\alpha\in\Autalg(A)}\alpha(I)}
\]
is nonzero and characteristic. By the observations at the start of this subsection,
$\Phi(J)$ is the closed sum of the ideals $\Phi(\alpha(I))$, so $\Phi(J)=J$.

If $A$ contains a nonzero abelian hereditary subalgebra $D$, take $0\ne f\in D_+$
and let $p$ be the support of $D$. For each irreducible $\pi$ on $H$,
$\pi^{**}$ maps the abelian algebra $D^{**}=pA^{**}p$ onto
$\pi^{**}(p)B(H)\pi^{**}(p)$. Thus $\pi^{**}(p)$ has rank at most one,
and so does $\pi(f)$. We may take $I=\I(f)$ by Proposition~\ref{prop:rank-one-ideal}.

Otherwise apply Lemma~\ref{lem:ideal-splitting} to $A$. The first three essential
ideals obtained there have nonzero intersection. An irreducible representation
nonzero on this intersection sends the three corresponding positive elements to
nonzero mutually orthogonal operators, so its dimension is at least three.
Apply Lemma~\ref{finite} in this representation with $n=3$. The elements
\[
 d_0=b_1b_1^*,\qquad f=b_2b_2^*,\qquad c=b_3b_3^*
\]
are pairwise orthogonal and generate the same nonzero ideal $I$.
Lemma~\ref{lem:ideal-splitting} applied to $\her(c)$ gives pairwise orthogonal
nonzero $c_k\in\her(c)_+$ with each $\I(c_k)$ essential in $I$.
Since every $c_k$ is orthogonal to both $d_0$ and $f$, the hypotheses of
Proposition~\ref{prop:orthogonal-ideal} hold.
\end{proof}

\begin{proof}[Proof of Theorem~\ref{thm:localalg}]
There is nothing to prove if $A=0$. Suppose first that $A$ is nonzero and unital.
Lemma~\ref{lem:local-bounded} gives injectivity.
Let $M$ be the closed sum of all characteristic ideals $J$ with $\Phi(J)=J$.
Then $M$ is characteristic and $\Phi(M)=M$ by the norm bounds in that lemma.

If $M\ne A$, the induced endomorphism $\overline\Phi$ on the nonzero separable unital algebra $A/M$
satisfies the same one-point hypothesis. Indeed, given $a+M$, choose a witness $\alpha_a$ at $a$.
Since $\alpha_a(M)=M$, it induces an algebra automorphism $\overline\alpha_a$ of $A/M$ with
\[
 \overline\Phi(a+M)=\Phi(a)+M=\alpha_a(a)+M=\overline\alpha_a(a+M).
\]
By Proposition~\ref{prop:characteristic} there is a nonzero characteristic ideal $N/M$ of $A/M$ such
that $\overline\Phi(N/M)=N/M$. Every algebra automorphism of $A$ descends to $A/M$,
so $N$ is characteristic in $A$. We have $\Phi(N)\subseteq N$.
Given $y\in N$, choose $x\in N$ with $y-\Phi(x)\in M=\Phi(M)$.
Thus $y\in\Phi(N)$, proving $\Phi(N)=N$. This contradicts the definition of $M$, since $M\subsetneq
N$. Consequently $M=A$ and $\Phi$ is surjective.

For nonunital $A$, the extension $\widetilde\Phi$ in \eqref{eq:unit} is
multiplicative and satisfies \eqref{eq:pointwise} by the unital extensions of the
witnesses. The unital case makes $\widetilde\Phi$ an algebra automorphism.
Since it induces the identity on $\widetilde A/A$, it maps $A$ onto itself.
Hence $\Phi\in\Autalg(A)$.
\end{proof}

\subsection{The roles of multiplicativity and separability}
\begin{example}\label{ex:transpose}
Transposition on $M_2(\C)$ is a surjective complex-linear isometry preserving the involution.
It is a local $*$-automorphism but reverses products, showing that multiplicativity is essential
in Theorem~\ref{thm:localalg} and Corollary~\ref{cor:localend}.
For each $X$, the matrices $X$ and $X^{\mathrm t}$ have the same eigenvalues and Frobenius
norm. In Schur triangular forms with the same ordering of the two eigenvalues, their off-diagonal
entries have the same modulus. A diagonal unitary adjusts their phases, showing that $X$ and
$X^{\mathrm t}$ are unitarily similar. This yields the required pointwise witnesses by unitary
conjugation.
\end{example}

The next example (cf. \cite[Example~3.2]{Mori}) shows why separability is needed in
Theorems~\ref{main:B} and~\ref{main:C}, even for multiplicative maps with $*$-automorphism
witnesses.
\begin{example}\label{ex:nonsep}
Let $\Gamma$ be an uncountable discrete set and $X$ its one-point compactification.
Identify $A=C(X)$ with $\C1+c_0(\Gamma)$. Choose an injective, nonsurjective map $s:\Gamma\to\Gamma$.
Define a unital $*$-endomorphism $\Phi:A\to A$ by fixing the constants and sending each coordinate
projection $e_\gamma$ to $e_{s(\gamma)}$. Explicitly, for $f\in c_0(\Gamma)$, its image equals
$f(\gamma)$ at $s(\gamma)$ and is zero off $s(\Gamma)$.
This preserves the $c_0$ condition, products and involution, but misses the coordinate projection
corresponding to any element of $\Gamma\setminus s(\Gamma)$.

For a finite set $F\subseteq A$, let $J$ be the union of the supports of the $c_0$ parts of its
elements. This set is countable since $\{\gamma:|f(\gamma)|\ge1/n\}$ is finite for each $f\in
c_0(\Gamma)$ and $n\ge1$. Both $\Gamma\setminus J$ and $\Gamma\setminus s(J)$ have cardinality
$|\Gamma|$, so $s|_J$ extends to a permutation of $\Gamma$.
The induced $*$-automorphism agrees with $\Phi$ on $F$.
Thus $\Phi$ is a nonsurjective 2-local $*$-automorphism and is locally a $*$-automorphism.
\end{example}

\section{Jordan maps on matrix corners}\label{sec:corners}
We now remove the multiplicativity assumption in Theorem~\ref{thm:localalg}.
Throughout this section and up to the proof of Theorem~\ref{thm:jordan}, let $A$ be a nonzero
separable unital $C^*$-algebra and $T:A\to A$ a complex-linear map satisfying \eqref{eq:pointwise}.
The nonunital case will follow from \eqref{eq:unit}. We have no continuity assumption on $T$.

A witness at $h+ik$ controls commuting self-adjoint elements $h,k$ once we know that $T(h)$ and $T(k)$
commute. We establish this for certain diagonal differences using five disjoint copies of an algebra
and three square-zero matrices. The resulting bounded Jordan maps on individual corners will be
related to $T$ by a compression identity.

\subsection{Separating diagonal differences}\label{copies}
Suppose $A$ contains a copy of $M_m(B)$, with $m\geq5$, for a $C^*$-algebra $B$.
For $b\in B$ write $b_i=e_{ii}\otimes b$ in this copy, and put $D_{ij}(b)=b_i-b_j$ for distinct
indices $i,j$.

\begin{lemma}\label{annih}
The images $T(D_{ij}(b))$ and $T(D_{kl}(c))$ annihilate each other in both orders if $i,j,k,l$ are
distinct, for any $b,c\in B$.
\end{lemma}
\begin{proof}
The square-zero argument below first gives anticommutation.
The matrix $\operatorname{diag}(1,-1)$ anticommutes with $e_{12}$ without annihilating it.
To go further we choose coefficients that sum to zero and whose cubes are all one.
Cubing then retains the minus sign in the anticommutation relation and gives a positive diagonal
element for $b\ge0$.

Choose an index $r$ outside the two pairs. Start with $b\geq0$, then extend linearly.
Let $\omega$ be either primitive cube root of unity and set
\[
 X=b_i+\omega b_j+\omega^2 b_r,\qquad Y=c_k-c_l.
\]
Both are sums of square-zero elements within their indicated positions.
Indeed the coefficients of $X$ sum to zero, so we only need differences. Use
\[
 \begin{pmatrix}1&0\\0&-1\end{pmatrix}
 =\frac12\begin{pmatrix}1&1\\-1&-1\end{pmatrix}
 +\frac12\begin{pmatrix}1&-1\\1&-1\end{pmatrix}
\]
and tensor with $b$ or $c$. Each square-zero summand for $X$ annihilates each summand for $Y$ in both
orders by disjointness of their positions. Since \eqref{eq:pointwise} ensures that $T$ preserves
square-zero elements, applying it to the sum of any two such summands from different groups and
squaring shows that their images anticommute. Summing gives $T(X)T(Y)=-T(Y)T(X)$.

Choose a witness $\alpha$ at $X$ and set $W=\alpha^{-1}(T(Y))$. Then $XW=-WX$, so
$X^3W=W(-X^3)$, where $X^3=b_i^3+b_j^3+b_r^3\geq0$.
For every polynomial $f$ one has $f(X^3)W=Wf(-X^3)$.
Approximate the positive part on $[-\|X^3\|,\|X^3\|]$ to obtain $X^3W=0$.
Since $X$ is normal, $X^3$ and $X$ have the same kernel in a faithful representation. Thus $XW=WX=0$.
Applying $\alpha$ gives $T(X)T(Y)=T(Y)T(X)=0$. The two triples $(1,\omega,\omega^2)$ obtained from the
two roots span the zero-sum hyperplane on these positions, so taking their linear combinations proves
the lemma.
\end{proof}

\begin{lemma}\label{extract}
There exist complex-linear maps $Y_i:B\to A$ such that
\begin{align}
 T(b_i-b_j)&=Y_i(b)-Y_j(b),\label{diff}\\
 Y_i(b)Y_j(c)&=0 \quad(i\ne j).\label{ann1}
\end{align}
For $b\geq0$ and \emph{every} witness $\alpha$ at $b_i-b_j$, $Y_i(b)=\alpha(b_i)$ and
$Y_j(b)=\alpha(b_j)$.
\end{lemma}
\begin{proof}
For $b\geq0$ and a witness $\alpha$ at $b_i-b_j$, put $Y_i^j(b)=\alpha(b_i)$.
This is well defined because $b_i=(b_i-b_j)_+$. Indeed, polynomial approximation of the
positive-part function on the spectrum of $b_i-b_j$ and boundedness of $\alpha$ show that
$\alpha(b_i)$ is determined by $\alpha(b_i-b_j)=T(b_i-b_j)$ alone.

\step{Independence of the partner}
Fix a reference position $r$. Put $U_l=T(b_l-b_r)$ for $l\ne r$.
For distinct $l,s,t\ne r$, Lemma~\ref{annih} applied to disjoint pairs gives
\[
 U_lU_s=U_lU_t=U_sU_t=U_sU_l.
\]
Indeed the three differences of successive expressions are $U_l(U_s-U_t)$, $(U_l-U_s)U_t$ and
$U_s(U_t-U_l)$. It follows that all $T(b_i-b_j)$ for this fixed $b$ commute.
Lemma~\ref{common}(2) at
$(b_i-b_j)+i(b_i-b_k)$ supplies one witness for both differences.
It must send $b_i$ to both $Y_i^j(b)$ and $Y_i^k(b)$. This proves independence.
Denote the result by $Y_i(b)$. Reversing the difference gives \eqref{diff} on $B_+$.

Choose disjoint pairs of indices, using one auxiliary partner for each index in \eqref{ann1}.
Apply Lemma~\ref{annih} to the two differences.
For each original self-adjoint difference, approximate the positive-part function uniformly
on its spectrum by polynomials with zero constant term. The corresponding polynomials in the
two images still annihilate each other. Since the respective witnesses are fixed and bounded,
passing to the limit gives \eqref{ann1} for positive inputs.

\step{Additivity}
The maps on $B_+$ are positively homogeneous. For $b,c\geq0$ put
\[
 D=Y_i(b+c)-Y_i(b)-Y_i(c).
\]
By \eqref{diff} this is independent of $i$. Using an index different from any prescribed $j$ shows
that $D$ annihilates every $Y_j(d)$, $d\geq0$, on both sides. In particular $D^2=0$.
For three distinct indices,
\[
 \begin{aligned}
 T\big(b_i+c_j-(b+c)_k\big)
 &=T(b_i-b_k)+T(c_j-c_k)\\
 &=Y_i(b)+Y_j(c)-Y_k(b+c)+D=:X+D.
 \end{aligned}
\]
The left side has a uniformly bounded exponential group because its argument is self-adjoint.
The same holds for $X$, since its three terms mutually annihilate and each is, up to sign,
the automorphic image of a positive element. But $e^{it(X+D)}=e^{itX}+itD$. Thus $D=0$.
Additivity and positive homogeneity give unique real-linear extensions to $B_{\sa}$ and then
complex-linear extensions to $B$, with \eqref{diff} and \eqref{ann1}.
\end{proof}

For $b\geq0$, Lemma~\ref{extract} identifies $Y_i(b)$ as the value at $b_i$ of a
witness chosen for $b_i-b_j$. The one-point hypothesis guarantees agreement with
$T$ only at the difference. By \eqref{diff},
\[
 T(b_i)-Y_i(b)=T(b_j)-Y_j(b)\qquad(b\in B).
\]
The diagonal differences leave this common term undetermined. We first show that
the $Y_i$ are bounded Jordan maps. For hereditary matrix subalgebras,
Proposition~\ref{corner} then relates them to $T$ by a compression identity.
When the infinite-dimensional irreducible representations separate points,
Proposition~\ref{localonC} uses the norm-preserving compression of Lemma~\ref{large}
to show that $T$ agrees with the $Y_i$ on the corresponding diagonal blocks.

\subsection{Recovering squares from three square-zero matrices}\label{continuity}

The next calculation applies in a matrix algebra over any $B$, without a unit in $B$.
Its only hypotheses on $T$ are linearity and preservation of elements with square zero.

\begin{lemma}\label{three}
For every $b\in B$ and $i\ne j$,
\[
 \big[T(D_{ij}(b))^2,T(D_{ij}(b^2))\big]=0.
\]
\end{lemma}
\begin{proof}
Write
\[
 H=T(D_{ij}(b)),\quad K=T(D_{ij}(b^2)),\quad
 P=T(e_{ij}\otimes b),\quad R=T(e_{ji}\otimes b).
\]
Our aim is to express $H^2$ as $PR+RP$ and make $K$ anticommute with both $P$ and $R$.
For the latter two relations we replace the diagonal entries $\pm b$ by $\pm b^2$,
keeping one off-diagonal entry at a time. The factor $b^3$ in the other entry then cancels the
diagonal contribution $b^4$. This gives the following three square-zero matrices in positions $i,j$,
for $t\in\C\setminus\{0\}$.
\begin{equation}\label{matrices}
 \begin{pmatrix} b & tb\\-t^{-1}b & -b\end{pmatrix},\quad
 \begin{pmatrix} b^2 & tb\\-t^{-1}b^3 & -b^2\end{pmatrix},\quad
 \begin{pmatrix} b^2 & tb^3\\-t^{-1}b & -b^2\end{pmatrix}.
\end{equation}
Apply $T$ to each matrix in \eqref{matrices}, square the result, and compare Laurent coefficients.
The constant coefficient for the first matrix, the coefficient of $t$ for the second and that of
$t^{-1}$ for the third give, respectively,
\[
 H^2=PR+RP,\qquad KP+PK=0,\qquad KR+RK=0.
\]
Consequently $K$ commutes with both $PR$ and $RP$.
\end{proof}

\begin{proposition}\label{Y}
The extracted maps $Y_i$ are bounded Jordan maps and are multiplicative on every abelian
$C^*$-subalgebra of $B$. If $b,c$ are commuting self-adjoint elements of $B$, the two differences
$D_{ij}(b),D_{ij}(c)$ admit a common witness for $T$.
\end{proposition}
\begin{proof}
\step{Preservation of squares}
Let $b\geq0$, and write $X_i=Y_i(b)$, $Z_i=Y_i(b^2)$.
By \eqref{diff}, \eqref{ann1} and Lemma~\ref{three},
\[
 0=[X_i^2+X_j^2,Z_i-Z_j]=[X_i^2,Z_i]-[X_j^2,Z_j].
\]
Put $C_i=[X_i^2,Z_i]$. Since $C_i=C_j$ and $X_i$ annihilates $C_j$ on both sides,
$[X_i^4,Z_i]=X_i^2 C_i+C_i X_i^2=0$. As $X_i$ is the image of $b_i\ge0$ under a bounded automorphism,
polynomial approximation of the fourth root on a real interval gives $[X_i,Z_i]=0$.

Therefore $T(D_{ij}(b))$ and $T(D_{ij}(b^2))$ commute.
Lemma~\ref{common}(2) gives a single witness $\alpha$ for these two self-adjoint differences.
By the positive-component assertion of Lemma~\ref{extract},
\[
 Y_i(b^2)=\alpha(b_i^2)=\alpha(b_i)^2=Y_i(b)^2.
\]
For $b,c\geq0$ apply the identity just obtained to $b+c$ and subtract the two individual identities.
This gives
\[
 Y_i(bc+cb)=Y_i(b)Y_i(c)+Y_i(c)Y_i(b).
\]
The cone $B_+$ spans $B$ over $\C$, so the identity holds everywhere by bilinearity.
For positive $b$, Lemma~\ref{extract} supplies a bounded exponential group for $Y_i(b)$.
The observation after Lemma~\ref{common} thus gives multiplicativity on abelian subalgebras.
For commuting self-adjoint $b,c$, equations \eqref{diff} and \eqref{ann1} now give commutation of the
images of the two differences. Lemma~\ref{common}(2) supplies a common witness.

\step{Continuity}
Fix $b\geq0$, and choose one witness $\beta$ for $D_{ij}(b)$.
For any positive $c$ in the $C^*$-algebra generated by $b$ without adjoining a unit,
take a common witness $\alpha$ for $D_{ij}(b),D_{ij}(c)$. Then
\[
 \alpha(b_i)=Y_i(b)=\beta(b_i),\qquad Y_i(c)=\alpha(c_i)=\beta(c_i).
\]
The last equality uses boundedness of the two automorphisms and $c_i\in C^*(b_i)$.
Thus $Y_i$ is bounded on $C^*(b)$. For $h=h^*$, the algebra $C^*(h)$ generated without adjoining a
unit is the orthogonal direct sum of $C^*(h_+)$ and $C^*(h_-)$. This gives boundedness there too.

As in Lemma~\ref{lem:local-bounded}, apply Cuntz's criterion \cite[Theorem~1.3]{Cuntz} to
$\varphi\circ Y_i$ for every $\varphi\in A^*$. The closed graph theorem now gives boundedness of $Y_i$
on $B$.
\end{proof}

\subsection{A compression identity for hereditary corners}\label{compression}

\begin{lemma}\label{expose}
Let $T\colon A\to A$ be complex-linear and satisfy \eqref{eq:pointwise}.
Suppose $d=d^*\in A$ has largest spectral value $1$, attained by a unique state $\rho$.
For any witness $\alpha$ at $d$, let $q=\alpha^{**}(p_\rho)$, where $p_\rho$ is the support of $\rho$.
Then
\[
 q\,T(a)\,q=\rho(a)q\qquad(a\in A).
\]
\end{lemma}
\begin{proof}
Set $R=\alpha^{-1}T$. For $a=a^*$ and real $t$, put $m_t=\max\sigma(d+ta)$.
A witness at $d+ta$ gives $m_t\in\sigma(d+tR(a))$. By spectral mapping,
$|p(m_t)|\le\|p(d+tR(a))\|$ for every polynomial $p$. Thus evaluation at $m_t$ defines a
unital functional of norm one on the unital algebra generated by $d+tR(a)$.
A norm-preserving Hahn--Banach extension $\rho_t$ to $A$ satisfies
$\rho_t(1)=\|\rho_t\|=1$ and hence is a state by
\cite[Proposition~II.6.2.5(ii)]{Blackadar}. Since $\rho_t(d+tR(a))=m_t$, we have
\[
 1+t\rho(a)\leq m_t
 =\rho_t(d)+t\,\operatorname{Re}\rho_t(R(a))
 \leq1+t\,\operatorname{Re}\rho_t(R(a)).
\]
Moreover $\operatorname{Im}\rho_t(R(a))=0$ for $t\ne0$. Since $|m_t-1|\le |t|\|a\|$, we have
\[
 |\rho_t(d)-1|\le |t|\big(\|a\|+\|R(a)\|\big).
\]
For fixed $a$ the right side tends to zero. By weak$^*$ compactness and uniqueness of the
maximizing state, $\rho_t\to\rho$ weak$^*$ as $t\to0$. The inequality
$t\rho(a)\le t\operatorname{Re}\rho_t(R(a))$ for both signs of $t$ now gives
$\rho(R(a))=\rho(a)$, and linearity extends this equality to all $a\in A$.
The states maximizing $d$ form a face of $S(A)$, so uniqueness implies that $\rho$ is pure.
Applying $\alpha^{**}$ to $p_\rho R(a)p_\rho=\rho(a)p_\rho$ proves the claim.
\end{proof}

\begin{proposition}\label{corner}
Suppose the copy of $M_m(B)$, $m\geq5$, in Subsection~\ref{copies} is hereditary in $A$.
Identify $B$ with the $i$-th diagonal corner $B_i$, and write $Y(b_i)=Y_i(b)$ on that corner. Then
\begin{equation}\label{cornerid}
 Y(x)T(a)Y(x)=Y(xax)\qquad(x\in B_i,\ a\in A).
\end{equation}
In particular, if $p$ is the support of $B_i$ and $Q=Y^{**}(p)$, then
\begin{equation}\label{pinch}
 Q\,T(a)\,Q=Y^{**}(pap).
\end{equation}
\end{proposition}

\begin{proof}
\step{A common witness inside a level set}
To apply Lemma~\ref{atom} we need a self-map of a hereditary subalgebra.
Fix a positive contraction $h\in B_i$. After normalizing $Y$ to fix $h$, we will use witnesses fixing
$h$ as well. Each such witness preserves the algebra
\[
 E=\{x\in A:hx=xh=x\}.
\]
The algebra $E$ equals $A\cap lA^{**}l$ for the spectral projection $l=\one{1}(h)$,
so it is hereditary. Moreover $x=hxh$ puts $E$ in $B_i$. Its open support is dominated by $l$.
Suppose $E\ne0$. By Lemma~\ref{extract} choose an automorphism $\alpha_0$ with $Y(h)=\alpha_0(h)$,
and put $U=\alpha_0^{-1}Y$. We claim that $U(E)\subseteq E$, and that $U|_E$ is pointwise implemented
on self-adjoint elements by automorphisms of $E$.

Indeed, for $x=x^*\in E$, write $h',x'$ for the copies in another diagonal corner $j$,
with extracted map $Y'$. We have $[h,x]=0$. By Proposition~\ref{Y}, a single automorphism $\alpha$
realizes $T$ on both $h-h'$ and $x-x'$. Since $h\geq0$, we have $\alpha(h)=Y(h)$.
Also, $x=h(x-x')h$, so
\[
 \alpha(x)=Y(h)\big(Y(x)-Y'(x')\big)Y(h)=Y(hxh)=Y(x)
\]
by annihilation and the Jordan triple identity.
Thus $\alpha_0^{-1}\alpha$ preserves $E$ in both directions and realizes $U(x)$.
This proves the claim.

\step{Testing rank-one supports}
Let $e$ be the support of $E$. A minimal projection $p_\rho$ of $E^{**}=eA^{**}e$ is minimal in
$A^{**}$ and is the support of a pure state $\rho$ of $A$.
To test $p_\rho$ we need only a peak element for $\rho$ in $B_i$.
Since $p_\rho\le e\le l$, we have $hp_\rho=p_\rho$. Choose a peak element $k_0$ for $\rho$
in $A$ by Lemma~\ref{lem:peak}. By heredity, $k=hk_0h$ belongs to $B_i$.
The identity
\[
 1-k=(1-h^2)+h(1-k_0)h
\]
shows that in the universal representation the $1$-eigenspace of $k$ is the intersection
of those of $h$ and $k_0$, since both summands are positive and $0\le h\le1$.
Hence $\one{1}(k)=p_\rho$ and $k^n\to p_\rho$ weak$^*$.

Let $k'$ be the copy of $k$ in the other position. Since $kk'=0$ and $k'\ge0$,
we have $\one{1}(k-k')=p_\rho$. Thus $\rho$ is the unique state taking value $1$ at $k-k'$.
A witness $\beta$ there satisfies $Y(k)=\beta(k)$ by Lemma~\ref{extract}.
Taking powers gives $Y^{**}(p_\rho)=\beta^{**}(p_\rho)$.
With $q_\rho=Y^{**}(p_\rho)$, the triple identity in the bidual gives
\[
 q_\rho Y^{**}(eae)q_\rho=Y^{**}(p_\rho a p_\rho)=\rho(a)q_\rho.
\]
Combining this with Lemma~\ref{expose} gives
\begin{equation}\label{polar}
 q_\rho\big(T(a)-Y^{**}(eae)\big)q_\rho=0\qquad(a\in A).
\end{equation}

\step{Passing from rank one to the corner}
Apply Lemma~\ref{atom} to $U|_E$, with $S=\delta^{-1}\circ U|_E$. Define
\[
 b=\alpha_0^{-1}(T(a)),\qquad
 D=(\delta^{-1})^{**}(ebe)-S^{**}(eae)\in E^{**}.
\]
Under the canonical inclusions $E^{**}\subseteq B_i^{**}\subseteq A^{**}$,
taking biduals in $U|_E=\alpha_0^{-1}\circ Y|_E$ gives
\[
 (U|_E)^{**}(z)=(\alpha_0^{-1})^{**}\big(Y^{**}(z)\big)\qquad(z\in E^{**}).
\]
Apply $(\alpha_0^{-1})^{**}$ to \eqref{polar} and use this identity for $z=p_\rho$ and $z=eae$.
Since $(U|_E)^{**}(p_\rho)\in eA^{**}e$, we may replace $b$ by $ebe$ between the two outer
factors. Applying $(\delta^{-1})^{**}$ in $E^{**}$ gives
\[
 S^{**}(p_\rho)D S^{**}(p_\rho)=0.
\]
On each selected summand $z_\pi$, apply \eqref{factor} and $V_\pi^{-1}$ to get
$p_\rho V_\pi^{-1}(z_\pi D)p_\rho=0$ for every rank-one projection there.
The outer factors coincide, so reversing the order gives the same identity.
Complex polarization gives $z_\pi D=0$. Joint faithfulness on $E$ alone would not give $D=0$ in
$E^{**}$. For $x\in E$, however,
\[
 S(x)D S(x)=\delta^{-1}\big(U(x)bU(x)-U(xax)\big)\in E
\]
by \eqref{jtriple}, $EAE\subseteq E$, and $U(E)\subseteq E$.
All selected representations annihilate this element, so it vanishes.
Applying $\alpha_0\delta$ gives \eqref{cornerid} for $x\in E$.

\step{Exhaustion}
Let $d$ be strictly positive in $B_i$. Choose continuous positive contractive cutoffs $u_n$ vanishing
on $[0,1/n]$ and equal to one on $[2/n,\infty)$. Then $u_n(d)$ is an approximate identity.
Take $h_n$ zero near zero and equal to one on the support of $u_n$.
The elements $u_n(d)x u_n(d)$ belong to the corresponding level algebra for $h_n(d)$ and converge to
$x$ in norm. Boundedness of $Y$ with $a$ fixed proves \eqref{cornerid}. Polarizing gives
\[
 Y(x)T(a)Y(y)+Y(y)T(a)Y(x)=Y(xay+yax)\qquad (x,y\in B_i).
\]
Replace $Y$ by $Y^{**}$ and use separate weak$^*$ continuity first in $x$ and then in $y$.
The equality now holds on $B_i^{**}\times B_i^{**}$. Taking $x=y=p$ gives \eqref{pinch}.
\end{proof}

\section{From compressions to a Jordan automorphism}\label{sec:jordan}
We next prove the part of Theorem~\ref{main:B} that concerns boundedness, the Jordan identity and
surjectivity. The classification of the possible reversals of multiplication will follow in
Section~\ref{class}.
\begin{theorem}\label{thm:jordan}
Let $A$ be a separable $C^*$-algebra. Every complex-linear $T:A\to A$ satisfying \eqref{eq:pointwise}
is a bounded Jordan automorphism.
\end{theorem}

We first treat the case in which the infinite-dimensional irreducible representations separate points.
We construct a hereditary matrix subalgebra with support $p$ such that compression by $p$ preserves
the norm on $A$. The corner identity of Proposition~\ref{corner} then gives boundedness of $T$.
Conjugating $p$ by invertible elements will recover the term lost when taking the square of a
compression.

\subsection{A matrix algebra that detects the norm}\label{matrix}

\begin{lemma}\label{large}
Suppose a countable family of infinite-dimensional irreducible representations $\pi_n$ is jointly
faithful on the separable unital algebra $A$. For each integer $m\geq2$ there is a hereditary
subalgebra $C\simeq M_m(B)$ in $A$ with support $p$ such that
\[
 \pi_n^{**}(p)=1\quad\text{for all }n,\qquad
 \|pap\|=\|a\|\quad(a\in A).
\]

\end{lemma}
\begin{proof}
\step{Successive cuts}
The Hilbert spaces $H_\ell$ of the representations are separable.
Enumerate a dense sequence from each $H_\ell$ in a single list of pairs $(\ell,\xi)$.
We construct blocks of $m$ elements, with different blocks annihilating one another in both orders,
also after taking adjoints. At any stage let $D$ be the remaining hereditary subalgebra,
initially $A$. If $q$ is its support, write
\[
 H_\ell(D)=\overline{\pi_\ell(D)H_\ell}=q_\ell H_\ell,
 \qquad q_\ell=\pi_\ell^{**}(q).
\]
At each stage $H_\ell(D)$ must be the orthogonal complement of the subspaces already retained and must
remain infinite-dimensional. A cut avoiding eigenvalues ensures the first condition.
One extra copy ensures the second. The compression of $\pi_\ell|_D$ to $H_\ell(D)$ is irreducible.
Indeed, the normal extension of $\pi_\ell$ maps $qA^{**}q$ onto $q_\ell B(H_\ell)q_\ell$,
and $D$ is weak$^*$ dense in $qA^{**}q$.

For the current pair $(n,\xi)$, skip the step if $q_n\xi=0$.
Otherwise complete $\xi_1=q_n\xi/\|q_n\xi\|$ to $m+1$ orthonormal vectors in $H_n(D)$.
Apply Lemma~\ref{finite} in $D$ to obtain $b_1,\ldots,b_{m+1}$ and $d$ with $b_i^*b_j=\delta_{ij}d$,
$b_1=d^{1/2}$ and $\pi_n(d)\xi_1=\xi_1$. Form
\[
 c=\sum_{i=1}^m b_i b_i^* .
\]
Choose $0<\lambda<1$ outside the point spectrum of every $\pi_\ell(c)|_{H_\ell(D)}$.
Only countably many values are excluded, since these operators are self-adjoint on separable spaces.
Retain the block
\[
 a_i=(c-\lambda)_+ b_i=b_i(d-\lambda)_+\quad(1\le i\le m)
\]
and replace $D$ by $D'=\overline{uDu}$, where $u=(\lambda1-c)_+$ is computed in the multiplier algebra
of $D$. The algebra $D'$ is hereditary in $D$ and hence in $A$, since $D'DD'\subseteq D'$.

\step{Orthogonality and the remaining spaces}
For $i\le m$ we have $cb_i=b_i d$. The range supports of the $b_i$ are orthogonal,
and the first is $s(d)$ since $b_1=d^{1/2}$. Thus $s(d)c=d$.
Since $b_i^*b_i=d$, each $b_i$ has right support $s(d)$, so $b_i c=b_i s(d)c=b_i d$.
Thus $b_i$ commutes with $c$, which proves the displayed formula for $a_i$ and gives $ua_i=a_i u=0$.
The block and its adjoints therefore annihilate $D'$ on both sides. Also $a_1\geq0$ and
\[
 a_i^*a_j=\delta_{ij}d(d-\lambda)_+^2,\qquad
 c'=\sum_{i=1}^m a_i a_i^*=c(c-\lambda)_+^2 .
\]
On $H_\ell(D)$, the support of $\pi_\ell(c')$ and the projection onto $H_\ell(D')$ are the spectral
projections of the compressed $\pi_\ell(c)$ for $(\lambda,\infty)$ and $[0,\lambda)$, respectively.
The second assertion follows by applying an approximate identity of $D$ between the two copies of $u$.
Since $\lambda$ is not an eigenvalue, these projections sum to the identity of $H_\ell(D)$.
The retained space for $\pi_n$ contains $q_n\xi$ because $\pi_n(c)\xi_1=\xi_1$.

In each $H_\ell(D)$ the $m+1$ range supports of $\pi_\ell(b_i)$ have equal rank by polar
decomposition. If the rank is infinite, the omitted last support supplies an infinite-dimensional
subspace of the kernel of $\pi_\ell(c)$. If it is finite, including zero, the compressed $\pi_\ell(c)$
has finite rank. In either case $H_\ell(D')$ remains infinite-dimensional.
This completes the induction.

\step{Assembling the blocks}
In the $r$-th retained block multiply all entries by the same positive scalar so that their norms are
at most $2^{-r}$. Denote the rescaled entries by $w_{r,i}$ and put
\[
 w_i=\sum_r w_{r,i},\quad b=w_1\ge0,\quad
 c_0=\sum_{i=1}^m w_iw_i^*,\quad p=s(c_0).
\]
Orthogonality gives $w_i^*w_j=\delta_{ij}b^2$. In each representation the retained spaces are
orthogonal, and at each finite stage their sum is the orthogonal complement of the current remaining
space. Every vector in the list thus belongs to the sum of the spaces retained by the time it is
processed. Their closed span is the range of $\pi_\ell^{**}(p)$, so $\pi_\ell^{**}(p)=1$ for all
$\ell$. By joint faithfulness on $A$, we have
\[
 \|a\|=\sup_\ell\|\pi_\ell^{**}(pap)\|\le\|pap\|\le\|a\| .
\]

Write $w_i=v_i b$ by polar decomposition. Since $v_i^*v_j=\delta_{ij}s(b)$, the map
\[
 [y_{ij}]\longmapsto\sum_{i,j} v_i y_{ij}v_j^*
\]
is an injective $*$-homomorphism from $M_m(\her(b))$ into $\her(c_0)$.
Indeed, approximating the entries by elements of $bAb$ puts the image in $A$, and its support on both
sides is under $p$. Conversely, $\sum_i v_i v_i^*=p$ and
\[
 v_i^*c_0 x c_0 v_j=b(w_i^*xw_j)b\in bAb\quad(x\in A).
\]
Reassembling these entries puts $c_0 A c_0$ in the image.
The image is closed, so it is all of $\her(c_0)$. Take $C=\her(c_0)$ and $B=\her(b)$.
\end{proof}

\subsection{Boundedness and the Jordan identity}\label{recover}

\begin{proposition}\label{localonC}
Assume that infinite-dimensional irreducible representations of $A$ separate points.
Choose a countable jointly faithful family $(\pi_n)$ of them and fix $C=M_{20}(B)$ with support $p$ as
in Lemma~\ref{large}. Every complex-linear $T\colon A\to A$ satisfying \eqref{eq:pointwise} is bounded
on $A$ and Jordan on $C$. For some $\alpha\in\Autalg(A)$,
\begin{equation}\label{sand}
 T^{**}(p)=Q=\alpha^{**}(p),\qquad
 T^{**}(pxp)=Q T^{**}(x) Q\qquad (x\in A^{**}).
\end{equation}
\end{proposition}
\begin{proof}
We first construct $Q$ using a witness and the bounded corner maps. We then estimate
$T(a)$ by the blocks of $QT(a)Q$. Two positions suffice to estimate any one block.
To test the Jordan identity on a pair of matrix entries in fixed coordinates we need at most four
indices. Five disjoint copies of each such block allow us to apply Lemma~\ref{extract},
which explains the choice $20=5\cdot4$.

Choose the countable family by approaching the norms of a dense sequence of elements of $A$.
The choice of $C$ depends only on $A$ and the family.
Identify each diagonal copy $B_i$ with $B$, write $p_i$ for its support, and set $Q_i=Y_i^{**}(p_i)$.
By Proposition~\ref{Y}, each $Y_i$ is a bounded Jordan map, so $Y_i^{**}$ preserves squares
and $Q_i$ is idempotent. Extending \eqref{ann1} by weak$^*$ continuity in each variable
separately gives $Q_iQ_j=0$ for $i\ne j$.

\step{The total support}
Choose a strictly positive element $b$ of $B$, put $h=\sum_{i=1}^{10}(b_i-b_{i+10})$ and take a
witness $\alpha$ at $h$. By \eqref{diff} and \eqref{ann1},
\[
 \alpha\Big(\sum_i b_i^2\Big)=\alpha(h)^2=T(h)^2=\sum_iY_i(b^2).
\]
Apply polynomials without constant term approximating $s^{1/(2r)}$ uniformly on $[0,\|b\|^2]$.
The summands annihilate one another, and $\alpha,Y_i$ are bounded and preserve powers. Thus
\[
 \alpha\Big(\sum_i b_i^{1/r}\Big)=\sum_iY_i(b^{1/r}),\qquad
 Q:=\alpha^{**}(p)=\sum_i Q_i
\]
by taking the weak$^*$ limit in $r$. In particular, applying the norm test of Lemma~\ref{large} to
$\alpha^{-1}(a)$ yields
\begin{equation}\label{detect}
 \|a\|\leq \|\alpha\|\|\alpha^{-1}\|\cdot\|QaQ\|\qquad(a\in A).
\end{equation}

\step{Compression to at most four positions}
For $F\subseteq\{1,\ldots,20\}$ with $1\le |F|\le4$, let $p_F=\sum_{i\in F}p_i$, $Q_F=\sum_{i\in
F}Q_i$, and let $C_F$ be the corresponding principal matrix subalgebra.
Choose five disjoint copies of this block with $F$ first, identifying the blocks by relabeling their
indices. The principal subalgebra on their union is hereditary and isomorphic to $M_5(C_F)$.
Apply the construction of Section~\ref{sec:corners} to this copy.
The resulting bounded Jordan map $Y_F$ agrees with $Y_i$ on $B_i$ for each $i\in F$.
Indeed, for a single positive entry the difference used to extract its image is $b_i-b_j$ for some
partner $j$, and Lemma~\ref{extract} makes the choice immaterial. Thus $Y_F^{**}(p_F)=Q_F$.
Proposition~\ref{corner} gives
\begin{equation}\label{compressionformula}
 Q_F T(a)Q_F=Y_F^{**}(p_F a p_F) \qquad (a\in A).
\end{equation}
For $G_{ij}=\{i,j\}$, allowing $i=j$, multiply this equality for $G_{ij}$ on the left by $Q_i$ and on
the right by $Q_j$. Summing the resulting estimates and using \eqref{detect} on $T(a)$ gives
\[
 \|T(a)\|\le \|\alpha\|\|\alpha^{-1}\|
 \left(\sum_{i,j=1}^{20}\|Q_i\|\|Y_{G_{ij}}\|\|Q_j\|\right)\|a\|.
\]
Each corner map $Y_{G_{ij}}$ in this finite sum is bounded by Proposition~\ref{Y},
so the estimate proves that $T$ is bounded.

Fix $F$ with $1\le |F|\le4$ and $a\in C_F$. By \eqref{compressionformula}, $Q_F T(a)Q_F=Y_F(a)$,
which is supported on both sides by $Q_F$. If either $i$ or $j$ is outside $F$, the compression of $a$
to $G_{ij}$ has at most one nonzero diagonal entry and no other entries.
Its image under $Y_{G_{ij}}$ is then zero or supported by $Q_k$ for $k\in F\cap G_{ij}$,
by the triple identity for $Y_k^{**}$. Applying \eqref{compressionformula} to $G_{ij}$ shows that
$Q_iT(a)Q_j=0$. It follows that
\[
 Q\big(T(a)-Y_F(a)\big)Q=0,\qquad T(a)=Y_F(a)\quad(a\in C_F),
\]
where the last equality uses \eqref{detect} on a difference in $A$.

\step{The Jordan identity and the bidual formula}
Any two entries $e_{ij}\otimes b$ and $e_{kl}\otimes c$ lie in $C_F$ for $F=\{i,j,k,l\}$.
Since $T$ agrees there with the Jordan map $Y_F$, bilinearity gives the Jordan product identity on
$C\times C$.

Now that $T$ is bounded and agrees with $Y_i$ on each $B_i$, we have $T^{**}(p_i)=Q_i$
and hence $T^{**}(p)=Q$.
Every single entry belongs to a two-position corner, so $T(C)\subseteq QA^{**}Q$.
This is the weak$^*$ closed fixed space of $y\mapsto QyQ$.
Thus $T^{**}(pxp)$ is supported by $Q$ for every $x\in A^{**}$.
Extend \eqref{compressionformula} weak$^*$ in $a$.
Its right side is unchanged on replacing $x$ by $pxp$. Taking $F=\{i,j\}$ yields
\[
 Q_i T^{**}(x)Q_j=Q_i T^{**}(pxp)Q_j .
\]
Summing proves \eqref{sand}.
\end{proof}

\begin{proposition}\label{infdim}
Under the hypotheses of Proposition~\ref{localonC}, $T$ preserves squares on $A$.
\end{proposition}
\begin{proof}
Put $L=\alpha^{-1}\circ T$ with the fixed $\alpha$ in \eqref{sand}.
Fix $n$ and let $R=\pi_n^{**}\circ L^{**}$. The compression formula and $\pi_n^{**}(p)=1$ give
\[
 R(p)=1,\qquad R(x)=R(pxp)\quad(x\in A^{**}),\qquad
 R|_{pA^{**}p}\ \text{is Jordan}.
\]
For the last assertion extend the polarized Jordan identity on $C$ by separate weak$^*$ continuity to
$C^{**}=pA^{**}p$.

For $a\in A$, the only term lost by squaring after compression is the product of the two off-diagonal
blocks relative to $p$. Indeed,
\[
 R(a^2)-R(a)^2
   =R\big(pa^2p-(pap)^2\big)
   =R\big(pa(1-p)ap\big).
\]
Conjugate $p$ by $1+ta$ and compress back to $p$.
The coefficient of $t$ vanishes since $p[a,p]p=0$, and the coefficient of $t^2$ is precisely
$pa(1-p)ap$. We will show that $R$ is constant on this curve near $t=0$.

For each $g\in A^\times$, $L\circ\Ad(g)$ satisfies \eqref{eq:pointwise}.
Apply Proposition~\ref{localonC} to this map with the \emph{same} $C,p$.
Its Jordan identity on $C$ implies that $(L\circ\Ad(g))^{**}(p)$ is idempotent.
Applying $\pi_n^{**}$ shows that $R(gpg^{-1})$ is idempotent.

Now take $g=1+ta$ for sufficiently small real $t$.
The idempotent $R(gpg^{-1})$ tends in norm to $R(p)=1$, so it is invertible near zero and hence equals
$1$. In $A^{**}$ we have
\[
 pgpg^{-1}p-p=-pg(1-p)g^{-1}p=t^2pa(1-p)ag^{-1}p ,
\]
since $(1-p)g^{-1}p=-t(1-p)ag^{-1}p$. By compression, the image of the left side under $R$ is
$R(gpg^{-1})-R(p)=0$. Dividing by $t^2$ for $t\ne0$ and letting $t\to0$ gives $R(pa(1-p)ap)=0$,
hence $R(a^2)=R(a)^2$. As the $\pi_n$ separate points of $A$, it follows that $L(a^2)-L(a)^2=0$ in
$A$. Thus $T=\alpha\circ L$ preserves squares.
\end{proof}

\subsection{Finite-dimensional representations}\label{mainend}

For the next lemma we drop the standing assumption of separability.

\begin{lemma}\label{RFD}
Let $A$ be a unital $C^*$-algebra and let $T\colon A\to A$ be complex-linear
and satisfy \eqref{eq:pointwise}.
For every finite-dimensional irreducible representation $\pi$ of $A$, the map $\pi T$ is bounded and
preserves squares.
\end{lemma}
\begin{proof}
Write $\pi(A)=M_n(\C)$, $R=\pi T$, $K=\ker R$ and $f=\Tr\circ R$.
For any witness $\alpha$, the map $\rho=\pi\circ\alpha$ is a continuous algebra epimorphism onto
$M_n(\C)$. The quotient $A/\ker\rho$ is a simple $C^*$-algebra of dimension $n^2$, hence
$*$-isomorphic to $M_n(\C)$. Thus $\rho$ is a quotient $*$-homomorphism followed by a similarity.
In particular, for $h=h^*$ the matrix $R(h)$ is diagonalizable with real spectrum, which is
nonnegative if $h\ge0$. Hence $f$ is a continuous positive linear functional, and for $b\ge0$
we have $f(b)=0$ if and only if $R(b)=0$.

\step{The kernel is closed}
If $h,k$ are self-adjoint and $h+ik\in K$, then $R(h)=-iR(k)$ has both real and purely imaginary
spectrum. Diagonalizability gives $R(h)=R(k)=0$, so $K$ is self-adjoint.
For $h=h^*$ choose a witness at $h+ih^2$. Then
\[
 R(h)+iR(h^2)=\rho(h)+i\rho(h)^2 .
\]
The right side is diagonalizable with spectrum on the parabola $s+is^2$, $s\in\R$.
If either term on the left vanishes, the spectrum lies on one of the coordinate axes.
Since the parabola meets each axis only at zero, both terms vanish. Thus
\[
 R(h)=0\quad\Longleftrightarrow\quad R(h^2)=0
 \quad\Longleftrightarrow\quad f(h^2)=0 .
\]
By continuity of $f$, the self-adjoint part of $K$ is closed, and hence so is $K$.

\step{The kernel is a two-sided ideal}
Let $b\ge0$ belong to $K$ and let $a=a^*$. A witness at $a+ib$ gives
$R(a)=\rho(a)+i\rho(b)$. Since $R(a)$ and $\rho(a)$ have real trace, taking imaginary parts
of the traces gives $\Tr\rho(b)=0$. Diagonalizability and the nonnegative spectrum give
\[
 \rho(b)=0,\qquad R(a)=\rho(a).
\]
Now fix $h=h^*\in K$ and take $b=h^2\in K$. For each self-adjoint $a\in\I(h)$, the corresponding
$\ker\rho$ contains $\I(h^2)=\I(h)$, so $R(a)=\rho(a)=0$.
Thus $\I(h)\subseteq K$ for every self-adjoint $h\in K$. Since $K$ is self-adjoint,
it is a two-sided ideal.

\step{The finite-dimensional quotient}
The induced linear map $A/K\to M_n(\C)$ is injective, so $A/K$ is finite-dimensional and $R$
is bounded. Let $a$ be a self-adjoint lift of a projection in $A/K$. Then $a^2-a\in K$.
Apply the preceding step with $b=(a^2-a)^2\in K$ to obtain $R(a)=\rho(a)$ and $\rho(b)=0$.
Since $a^2-a$ is self-adjoint and $\ker\rho$ is a closed ideal, $a^2-a\in\ker\rho$.
Thus $R(a)$ is idempotent.

The induced map therefore sends projections to idempotents. The sum of two orthogonal projections
is a projection, so their images have zero Jordan product. The finite-dimensional spectral theorem
gives preservation of squares on self-adjoint elements. Polarization and complex linearity extend
it to all elements, and hence $R$ preserves squares.
\end{proof}

\begin{proof}[Proof of Theorem~\ref{thm:jordan}]
The zero algebra is immediate. By \eqref{eq:unit} we may work in the unitization.
For the rest of the proof assume $A$ is nonzero and unital.
Lemma~\ref{RFD} treats each finite-dimensional irreducible representation separately.
For the infinite-dimensional ones, put
\[
 I_\infty=\bigcap_{\dim H_\pi=\infty}\ker\pi,
\]
where the intersection is over the infinite-dimensional irreducible representations of $A$ and the
empty intersection is $A$. This ideal is characteristic.
Indeed, for $\alpha\in\Autalg(A)$ the map $\pi\circ\alpha$ induces an algebra isomorphism from
$A/\ker(\pi\circ\alpha)$ onto $\pi(A)$. By Gardner's theorem
\cite[Theorem~2.3]{Pitts}, this isomorphism is similar to a $*$-isomorphism onto $\pi(A)$.
Composing with the quotient map gives an irreducible $*$-representation on $H_\pi$.
Thus $\alpha^{-1}(\ker\pi)$ is the kernel of an irreducible representation of the same dimension.
Applying this also to $\alpha^{-1}$ gives $\alpha(I_\infty)=I_\infty$.

Every witness preserves $I_\infty$, so $T(I_\infty)\subseteq I_\infty$.
By linearity $T$ induces a map satisfying \eqref{eq:pointwise} on $A/I_\infty$.
If this quotient is nonzero, its infinite-dimensional irreducible representations separate points.
Propositions~\ref{localonC} and~\ref{infdim} give boundedness and the Jordan identity on that
quotient. Each infinite-dimensional irreducible representation of $A$ factors through it.
Together with Lemma~\ref{RFD} this shows that $\pi T$ is bounded and preserves squares for every
irreducible $\pi$ of $A$. Separation gives the Jordan identity on $A$.
If $a_j\to0$ and $T(a_j)\to b$, then $\pi(b)=0$ for all these $\pi$, so $b=0$.
The closed graph theorem gives boundedness of $T$.

It remains to prove surjectivity. Example~\ref{ex:normalize} shows that the second iterate
of $T$ itself may still reverse multiplication.
Choose $\delta\in\Autalg(A)$ as in Lemma~\ref{atom} and put $S=\delta^{-1}\circ T$.
Then $S^2$ is multiplicative.
For each $x\in A$ put $\gamma_x=\delta^{-1}\circ\alpha_x$. Then
\[
 S(x)=\gamma_x(x),\qquad
 S^2(x)=(\gamma_{S(x)}\circ\gamma_x)(x).
\]
Thus $S^2$ is a complex-linear multiplicative map on a separable $C^*$-algebra, with an algebra
automorphism as witness at each element. By Theorem~\ref{thm:localalg}, $S^2$ is an algebra
automorphism. Since $A=S^2(A)\subseteq S(A)$, both $S$ and $T$ are onto.
Locality and linearity give injectivity. The inverse preserves squares by bijectivity and is bounded
by the bounded inverse theorem. In the nonunital case the extension fixes the scalar quotient,
so every preimage of an element of the original algebra belongs to that algebra.
\end{proof}

\section{Classification on separable \texorpdfstring{$C^*$}{C*}-algebras}\label{class}

We return to the original separable algebra $A$, possibly nonunital.
In the notation of \eqref{eq:transpose}, a \emph{matrix summand} means a closed two-sided ideal
$J_\lambda\simeq M_{n_\lambda}(\C)$ with $n_\lambda\geq2$.
Its identity $e_\lambda$ is central in $A$, since $ae_\lambda=e_\lambda ae_\lambda=e_\lambda a$.
Distinct such ideals are orthogonal. There are at most countably many by separability.
Fix $*$-isomorphisms, and write $a_\lambda=e_\lambda a$ in matrix coordinates.
We regard a single matrix as an element of $A$ supported on that summand when inserting it in a sum.

\begin{theorem}\label{classify}
Let $A$ be a separable $C^*$-algebra. A complex-linear map $T:A\to A$ satisfies \eqref{eq:pointwise}
if and only if
\[
 \begin{gathered}
 T=\tau_{\mathcal S}\circ\Phi,\qquad \Phi\in\Autalg(A),\\
 \tau_{\mathcal S}(a)=a+\sum_{\lambda\in\mathcal S}
               (a_\lambda^{\mathrm t}-a_\lambda),
 \end{gathered}
\]
where the family $\mathcal S$ of matrix summands in the range algebra satisfies the following two
conditions.
\begin{enumerate}
\item Only finitely many $\lambda\in\mathcal S$ have $n_\lambda\geq3$.
\item For each $a\in A$ and $\varepsilon>0$, only finitely many $\lambda\in\mathcal S$ with $n_\lambda=2$
satisfy
\[
  \dist(a_\lambda,\C 1_2)\geq\varepsilon .
\]
\end{enumerate}
The displayed series converges in norm for every $a\in A$. The set $\mathcal S$ is determined by $T$.
For $*$-automorphism witnesses, $\Phi$ must be a $*$-automorphism and all the summands in $\mathcal S$
must have size two. These additional conditions are also sufficient.
\end{theorem}

Condition~(2) concerns every $a\in A$. On the closed sum of the selected ideals it holds
automatically, since the coordinate norms tend to zero off finite sets.

\subsection{The ideal measuring failure of multiplicativity}
Assume that $T$ satisfies \eqref{eq:pointwise}.
By Theorem~\ref{thm:jordan} $T$ is a bounded bijective Jordan map with bounded inverse.
For every irreducible representation $\pi$ of $A$, the algebra $\pi(A)$ is prime.
Indeed, if $x\pi(A)y=0$ and $y\ne0$, a nonzero vector in the range of $y$ is cyclic, forcing $x=0$.
Thus Herstein's theorem \cite{HersteinJordan} applies to the Jordan epimorphism $\pi T\colon
A\to\pi(A)$. It is either multiplicative or anti-multiplicative.

Write $J$ for the closed two-sided ideal generated by all the defects $T(xy)-T(x)T(y)$, $x,y\in A$.
For an irreducible representation $\pi$, we have $\pi(J)\ne0$ precisely when $\pi T$ fails to be
multiplicative. In that case $\pi T$ reverses products and $\pi(A)$ is noncommutative.

For any $a\in J$, choose an automorphism $\gamma$ with $\gamma(T^{-1}a)=a$, and let $F=T\gamma^{-1}$.
It fixes $a$. For each irreducible $\pi$, the maps $\pi F$ and $\pi T$ have the same multiplication
rule, since $\gamma^{-1}$ is multiplicative. For this choice of $F$ and all $x,y\in A$, we obtain
\begin{equation}\label{fixedanti}
 F(ay)=F(y)a,\quad F(ya)=aF(y),\quad F(xay)=F(y)aF(x).
\end{equation}
Indeed, in each irreducible representation annihilating $J$ both sides of each identity vanish,
since $F(a)=a$. All other irreducible representations reverse the order of products under $F$.

\subsection{A common obstruction for both classifications}
The next two lemmas are stated without separability.
This will allow us to apply them also to central summands of arbitrary von Neumann algebras.
\begin{lemma}\label{obstruct}
Let $L$ be an ideal of a $C^*$-algebra $D$. Suppose that for each $a\in L$ there is a bounded linear
bijection $F:D\to D$ fixing $a$ and satisfying \eqref{fixedanti} for all $x,y\in D$.
Then $L$ contains no $*$-isomorphic copy of $M_3(C_0(K\setminus\{0\}))$ for a compact
$K\subset[0,\infty)$ with zero an accumulation point of its positive part.
\end{lemma}

\begin{proof}
Every complex matrix is similar to its transpose.
To see how a uniform bound can fail, consider the two-step shift $B=u e_{12}+w e_{23}$ in $M_3(\C)$,
with $u,w>0$. Transposition followed by reversal of the basis interchanges the weights.
For $P=e_{11}$ and $Q=e_{33}$, the first row $PB$ and last column $BQ$ have norms $u$ and $w$,
respectively, while $B^2=PB^2Q=uw e_{13}$. Thus
\[
 \frac{\|PB^2Q\|}{\|PB\|^2}=\frac{w}{u},\qquad
 \frac{\|PB^2Q\|}{\|BQ\|^2}=\frac{u}{w}.
\]
With $u=t$ and $w=t^2$ these ratios are $t$ and $1/t$. Only the first stays bounded as $t\downarrow0$.
Since the map $F$ need not preserve individual fibers, we express the first bound as an inequality in
$D$ and use \eqref{fixedanti} to reverse it.

Write $h(t)=t$ on $K\setminus\{0\}$. In the putative copy take
\[
 a=e_{12}h+e_{23}h^2,\qquad v=e_{23}h^2 .
\]
We have $a^2=av=e_{13}h^3$. The scalar factorization $w^2=(uw)(w/u)$ now gives
$v^*v=e_{33}h^4=(a^2)^*(e_{13}h)$. The remaining factor $h$ vanishes at zero, so $e_{13}h$ belongs to
the copy. Thus for $x,y\in D$,
\[
 \begin{aligned}
 \|vx\|^2&=\|(a^2x)^*(e_{13}h)x\|
              \le\|h\|\|a^2x\|\|x\|,\\
 \|ya^2x\|^2&\le\|ya\|^2\|vx\|^2
              \le\|h\|\|ya\|^2\|a^2x\|\|x\|.
 \end{aligned}
\]
Fix the map $F$ supplied by the hypothesis for this $a$.
Its inverse is bounded by the bounded inverse theorem.
Given arbitrary $Y,Z\in D$, let $x=F^{-1}(Y)$ and $y=F^{-1}(Z)$. Formula~\eqref{fixedanti} gives
\[
 F(ya)=aZ,\qquad F(a^2x)=Ya^2,\qquad
 F(ya^2x)=F(ax)aF(y)=Ya^2Z .
\]
Applying the bounds for $F$ and $F^{-1}$ to the preceding estimate gives
\begin{equation}\label{obstructionbound}
 \|Ya^2Z\|^2\le C\|aZ\|^2\|Ya^2\|\|Y\|,
 \qquad C=\|h\|\|F\|^2\|F^{-1}\|^4 .
\end{equation}

We now localize $P$ and $Q$ near a positive spectral value to recover the second ratio.
For each positive $t\in K$ choose a continuous function $0\le g\le1$ with $g(t)=1$ supported in
$[t/2,2t]$. With $Y=e_{11}g(h)$ and $Z=e_{33}g(h)$, we have
\[
 \|Ya^2 Z\|\ge t^3,\qquad \|aZ\|\le 4t^2,\qquad
 \|Ya^2\|\le 8t^3,\qquad\|Y\|=1 .
\]
Thus \eqref{obstructionbound} gives $t^6\le128Ct^7$, or $C\ge1/(128t)$.
The element $a$ and the map $F$ were fixed before choosing $t$, so $C$ is independent of $t$.
This contradicts the existence of positive $t\in K$ tending to zero.
\end{proof}

\begin{lemma}\label{lem:large-dim}
Let $L$ be a $C^*$-algebra containing none of the algebras excluded in Lemma~\ref{obstruct}.
Then $L$ is the direct sum of finitely many full matrix algebras of size at least three and an algebra
all of whose irreducible representations have dimension at most two. Either part may be zero.
\end{lemma}
\begin{proof}
Let $\pi$ be an irreducible representation of $L$ of dimension at least three.
Lemma~\ref{finite}, applied inside $L$ to three orthonormal vectors, gives a copy of $M_3(\her(b))$ in
$L$ with $b\in L_+$ and $\pi(b)\ne0$.

If $\her(b)$ were infinite-dimensional, it would contain a sequence of pairwise orthogonal
positive elements $f_n$ of norm one~\cite[Theorem~II.3.2.12]{Blackadar}.
For $h=\sum_{n\ge1}2^{-n}f_n$, the spectrum $K=\sigma(h)$ contains $2^{-n}$ for every $n\ge1$.
Thus $L$ would contain a copy of $M_3(C^*(h))\simeq M_3(C_0(K\setminus\{0\}))$,
contrary to the hypothesis.

Hence $\her(b)$ is finite-dimensional. Choose a minimal projection $p$ there with $\pi(p)\ne0$.
Heredity gives $pLp=\C p$. The projection $\pi(p)$ has rank one, since for any unit vector $\xi$ in
its range, $\pi(L)\xi$ is dense and $\pi(p)\pi(L)\xi=\C\xi$.
Writing $\I(p)$ for the ideal generated in $L$, we get $\pi(\I(p))=K(H_\pi)$, as the products
$\pi(x)\pi(p)\pi(y)$ span a dense set of finite-rank operators.
The restriction of $\pi$ to $\I(p)$ is faithful.
Indeed, if $b'\in \I(p)\cap\ker\pi$, then $pLb'Lp=0$, so $\I(p)b'\I(p)=0$, whence $b'=0$ by an
approximate identity.

If $H_\pi$ were infinite-dimensional, countably many orthogonal three-dimensional blocks inside
$K(H_\pi)$ would give $M_3(c_0)$, excluded by hypothesis with $K=\{0\}\cup\{2^{-k}:k\geq1\}$.
Thus $\I(p)$ is a finite matrix summand. There are only finitely many such summands of size at least
three in $L$, since otherwise one three-dimensional corner in each of a countable subfamily gives the
same forbidden copy.
Every irreducible representation of dimension at least three is nonzero on one of these unital ideals.
Their identities are central in $L$, so removing their finite sum leaves only representations of
dimension at most two.
\end{proof}

Apply Lemmas~\ref{obstruct} and~\ref{lem:large-dim} to $J\subseteq A$ using \eqref{fixedanti}.
Each finite matrix summand of $J$ is an ideal of $A$ and has central identity in $A$.
It remains to analyze the ideal left over after removing the summands of size at least three.

\subsection{The two-dimensional part}

\begin{lemma}\label{two}
Remove from $J$ the finite sum of its matrix summands of size at least three.
The remaining ideal $J_2$ is a $c_0$-sum of two-by-two matrix summands.
Its coordinates satisfy condition (2) of Theorem~\ref{classify} for every $a\in A$.
\end{lemma}
\begin{proof}
Assume $J_2\ne0$. Every irreducible representation of $J_2$ extends uniquely to an
irreducible representation of $A$ on the same space \cite[II.6.1.6]{Blackadar}.
By Lemma~\ref{lem:large-dim} its dimension is at most two, and a character would annihilate
every multiplicative defect, hence all of $J$. Thus $J_2$ is two-homogeneous.
By Fell's theorem \cite[Theorem~3.2, pp.~249--250]{Fell}, it is the algebra of continuous sections
vanishing at infinity of a locally trivial $M_2(\C)$-bundle over its locally compact Hausdorff
spectrum $X$. See also \cite[p.~522]{TT}. Since $X$ is Hausdorff, the kernel map
identifies $X$ with $\operatorname{Prim}(J_2)$, which is second countable by separability
\cite[II.6.5.7 and~II.6.5.13]{Blackadar}. Thus $X$ is metrizable.
Write $\pi_x$ for evaluation at $x$ in chosen $*$-coordinates, extended to $A$.
The distance to the scalar matrices is independent of the choice of these coordinates.

\step{A single element prescribing alternating fiber tests}
Suppose for some $a_0\in A$ and $\varepsilon>0$ there are infinitely many distinct points with
$\dist(\pi_x(a_0),\C 1_2)\geq\varepsilon$.
Pass to a sequence $x_j$ with pairwise disjoint relatively compact trivializing neighborhoods.
This selection is possible in a locally compact metrizable space.
If the points have an accumulation point, use a subsequence tending to it and disjoint shrinking
annuli. Otherwise they form a closed discrete set and one can use balls of radius less than one third
the distance to the other points, shrinking further for trivializations.

Pass to a subsequence along which $\pi_{x_j}(c)\to\rho(c)$ for every $c\in A$.
Indeed we may first choose a diagonal subsequence on a countable dense set, since the maps are
contractive with finite-dimensional target, and then use contractivity again.
The limit $\rho$ is a $*$-homomorphism with nonscalar range by the test at $a_0$.
Its range contains a rank-one projection. To see this, take a nonscalar self-adjoint matrix in the
range and isolate a nonzero simple eigenvalue by a continuous function vanishing at zero.
After a common unitary change of coordinates, fix $b\in A$ with $\rho(b)=p=e_{11}$.
Adjust each local trivialization by a constant unitary conjugation so that its coordinates at $x_j$
agree with the ones just chosen.

We use a single section to impose two conditions.
Its trace will force the normalized map $F$ fixing the section to preserve the evaluation kernels at
the points $x_j$. Its alternating values will then force incompatible limits for the images of $p$.

Within the chosen neighborhoods take functions $0\leq f_j\leq1$ of compact support,
attaining one only at $x_j$. Choose distinct $\theta_j\in(0,\pi)$.
In the respective local coordinates form the section
\[
 a=\sum_{j\ge1}2^{-j}e^{i\theta_j} f_j D_j,\qquad
 D_j=\begin{cases} p & j\ \text{even},\\
                    1_2+e_{12} & j\ \text{odd}.
       \end{cases}
\]
Each term extends by zero and the series converges in $J_2$.
The scalar trace of $a(x_j)$ is nonzero and occurs at $x_j$ alone, by the distinct arguments and the
strictly positive real traces of the two matrices.

\step{Why the evaluation points are fixed}
Choose $F=T\gamma^{-1}$ as in \eqref{fixedanti} for this single section $a$.
For every $j$, the map $\pi_{x_j}F\colon A\to M_2(\C)$ is a bounded anti-epimorphism.
Composing with transposition shows that $A/\ker(\pi_{x_j}F)$ is a simple
four-dimensional $C^*$-algebra, hence $*$-isomorphic to $M_2(\C)$.
Let $\sigma_j$ be the quotient map followed by such a $*$-isomorphism.
Since $\pi_{x_j}F(a)=\pi_{x_j}(a)\ne0$, the restriction of $\sigma_j$ to $J_2$ is
nonzero and hence irreducible \cite[II.6.1.8]{Blackadar}. It is therefore unitarily
equivalent to evaluation at some $y_j\in X$. By uniqueness of extension from $J_2$,
$\sigma_j$ and $\pi_{y_j}$ are unitarily equivalent on $A$. Thus
\[
 \ker(\pi_{x_j}F)=\ker\sigma_j=\ker\pi_{y_j}.
\]
Passing to this common quotient gives
\[
 \pi_{x_j}F=\beta_j\pi_{y_j}\quad\text{on }A,\qquad
 \|\beta_j\|\le\|F\|,
\]
where $\beta_j$ is a matrix anti-automorphism. The estimate follows from the quotient norm for
$\pi_{y_j}$. Such a $\beta_j$ preserves the trace, since its composition with transposition is inner.
As $F(a)=a$, the uniqueness of the trace value at $x_j$ gives $y_j=x_j$, and consequently
$\beta_j(D_j)=D_j$.

We therefore have
\[
 \|\beta_j(p)-\pi_{x_j}F(b)\|
 \le\|F\|\|p-\pi_{x_j}(b)\|\longrightarrow0.
\]
Applying the pointwise convergence to $F(b)$ and using the preceding estimate, we obtain
$\beta_j(p)\to\rho(F(b))$.
On even indices it equals $p$. On odd indices we have $\beta_j(e_{12})=e_{12}$ and hence
\[
 \beta_j(p)e_{12}=\beta_j(e_{12}p)=0.
\]
Passing to the limit gives $p e_{12}=0$, a contradiction.

We have proved the finite-exception condition on $X$ for every $a\in A$.
Every point of $X$ is isolated. Otherwise a section of $J_2$ equal to a fixed nonscalar matrix in
local coordinates near a non-isolated point violates that condition.
Consequently $J_2$ is a $c_0$-sum of matrix algebras, each of which is a unital ideal of $A$.
\end{proof}

\subsection{The converse and uniqueness}

\begin{proof}[Completion of the proof of Theorem~\ref{classify}]
Suppose $\mathcal S$ satisfies the two conditions. The bound
\[
 \|a_\lambda^{\mathrm t}-a_\lambda\|\le2\dist(a_\lambda,\C 1_{n_\lambda})
\]
shows that the differences form a $c_0$-family.
Orthogonality of the ideals gives norm convergence of the series defining $\tau_{\mathcal S}$.
Each irreducible representation sends the mutually orthogonal central projections $e_\lambda$ to zeros
and at most one identity. If they all vanish, the representation annihilates the closed sum of the
selected ideals and $\tau_{\mathcal S}$ leaves that representation unchanged.
Otherwise the representation sees precisely one selected matrix summand, on which transposition is an
isometric Jordan involution preserving adjoints.
Since irreducible representations separate points and determine the norm, $\tau_{\mathcal S}$ is a
complex-linear isometry preserving adjoints and Jordan products, with $\tau_{\mathcal S}^2=\id$.

For a fixed $a\in A$, choose an invertible $u_\lambda$ taking $a_\lambda$ to $a_\lambda^{\mathrm t}$
by similarity. Such a similarity exists by the Jordan canonical form.
When $n_\lambda=2$ we can choose $u_\lambda$ unitary by Example~\ref{ex:transpose}.
Only finitely many selected summands have size greater than two. For this fixed choice
of the $u_\lambda$, define
\[
 \gamma_a(c)=c+\sum_{\lambda\in\mathcal S}
 (u_\lambda c_\lambda u_\lambda^{-1}-c_\lambda)\qquad(c\in A).
\]
For every $c\in A$ and each selected summand of size two,
\[
 \|u_\lambda c_\lambda u_\lambda^{-1}-c_\lambda\|
 \le 2\dist(c_\lambda,\C 1_2).
\]
Thus condition~(2) gives norm convergence for every $c$. The same estimate applies to the
inverse formula with $u_\lambda^{-1}$ in place of $u_\lambda$. Checking products and the two
compositions in irreducible representations gives $\gamma_a\in\Autalg(A)$.
Since $\gamma_a(a)=\tau_{\mathcal S}(a)$, this proves locality for $\tau_{\mathcal S}$
and hence for $\tau_{\mathcal S}\Phi$.

Conversely, starting with $T$, Lemmas~\ref{obstruct}, \ref{lem:large-dim} and~\ref{two} identify $J$
with the closed sum of a family $\mathcal S$ satisfying the two conditions.
The composition $\Phi=\tau_{\mathcal S}T$ is bijective.
Its images in all irreducible representations are multiplicative, by cancellation of the two reversals
on each selected summand and by the definition of $J$ elsewhere.
Thus $\Phi\in\Autalg(A)$ and $T=\tau_{\mathcal S}\circ\Phi$.
The summands in $\mathcal S$ are exactly the matrix summands where the output coordinate of $T$ fails
to be multiplicative. They are intrinsic, even though the chosen transpose depends on matrix
coordinates.

Finally, suppose the witnesses can all be chosen to preserve the involution.
Then $T$ is isometric and, by testing self-adjoint elements, preserves adjoints.
Hence $\Phi$ also preserves adjoints. If a summand in $J$ has size at least three,
let $\pi$ be its coordinate representation. Take $a=e_{12}+2e_{23}$ supported there
and choose a $*$-automorphism $\gamma$ so that $F=T\gamma^{-1}$ fixes $a$.
Then $F$ is an isometry preserving adjoints and $\pi F$ reverses products.
Since $a^2a^*=4e_{12}$ and $a^*a^2=2e_{23}$, we obtain
\[
 4=\|\pi(a^2a^*)\|=\|\pi F(a^*a^2)\|\le\|a^*a^2\|=2,
\]
a contradiction. Conversely, when all the selected summands have size two and $\Phi$ is a
$*$-automorphism, the witnesses constructed above preserve the involution.
\end{proof}

\begin{corollary}\label{reflexivity}
For a separable $C^*$-algebra $A$, every complex-linear local algebra automorphism of $A$ is an
algebra automorphism if and only if $A$ has no matrix summand of size at least two.
With $*$-automorphism witnesses and the $*$-automorphism conclusion, exactly the summands of size two
must be excluded.
\end{corollary}

\begin{proof}
For necessity transpose a single matrix summand of the indicated size.
For sufficiency apply Theorem~\ref{classify} with $\mathcal S=\varnothing$.
\end{proof}

\begin{example}\label{ex:coordinates}
The algebra $C([0,1],M_n(\C))$ has a matrix quotient at every point but no matrix direct summand.
Indeed its only central projections are $0$ and $1$, and the whole algebra is infinite-dimensional.
Hence every local algebra automorphism is multiplicative.

On $c_0(\N,M_2(\C))$ any family of coordinates may be transposed.
On the algebra of convergent $M_2(\C)$-valued sequences, a constant nonscalar sequence violates
condition~(2) for every infinite family. Coordinatewise transposition also transposes the limit
and defines a Jordan automorphism that fails \eqref{eq:pointwise}. For the constant sequence
with value $e_{12}$, the series in \eqref{eq:transpose} diverges in norm.

Even when \eqref{eq:transpose} converges in norm for every input, locality can fail.
Let $D_2\subset M_2(\C)$ be the diagonal algebra and put
\[
 A_D=\{(x_n)\in\ell^\infty(\N,M_2(\C)): x_n\to d\text{ for some }d\in D_2\}.
\]
If $x_n\to d\in D_2$, then $x_n^{\mathrm t}-x_n\to d^{\mathrm t}-d=0$. Thus
\eqref{eq:transpose} with all coordinates selected converges in norm and gives the
coordinatewise transpose $\tau$. Yet $\tau$ reverses multiplication on every coordinate,
so all coordinates would have to belong to $\mathcal S$ in Theorem~\ref{classify}.
But $\dist(e_{11},\C 1_2)=1/2$, so the constant sequence with value $e_{11}$
violates condition~(2). Thus $\tau$ fails \eqref{eq:pointwise}.
\end{example}

\section{Surjective local algebra automorphisms of von Neumann algebras}\label{von}
We now assume surjectivity and drop separability. Liu and Wong's theorem gives the Jordan identity.
The restrictions in dimensions at least three will follow from Lemmas~\ref{obstruct}
and~\ref{lem:large-dim}.

\begin{theorem}\label{vntheorem}
Let $M$ be a von Neumann algebra. A complex-linear surjection $T:M\to M$ satisfies
\eqref{eq:pointwise} if and only if $T=\tau\circ\Phi$ for an algebra automorphism $\Phi$ of $M$ and a
map $\tau$ of the following form. There is a central decomposition of the output algebra
\[
 M=M_0\oplus M_2(B)\oplus\bigoplus_{j=1}^r M_{n_j}(\C),
 \qquad r<\infty,\quad n_j\geq3.
\]
Here $B$ is an abelian von Neumann algebra, the indicated parts may be zero, and $\tau$ is the
identity on $M_0$ and the matrix transpose on each of the other parts.
On $M_2(B)$ the formula is $[b_{ij}]\mapsto[b_{ji}]$, without taking adjoints.
For $*$-automorphism witnesses the same statement holds with $r=0$ and $\Phi$ a $*$-automorphism.
\end{theorem}
\begin{proof}
Assume first that $T$ satisfies \eqref{eq:pointwise}.
Since $T$ has range $M$, it is bounded and Jordan by Liu and Wong \cite[Theorem~2.3]{LiuWong}.
Locality and linearity give injectivity, so $T$ has a bounded inverse.
Let $J$ be the norm-closed ideal generated by the multiplicative defects as in Section~\ref{class},
and write its ultraweak closure as $zM$ for a central projection $z$.
For each irreducible representation $\pi$ of the underlying $C^*$-algebra, Herstein's theorem
\cite{HersteinJordan} shows that $\pi T$ preserves or reverses multiplication.
Accordingly, $\pi$ annihilates either $J$ or every reverse defect $T(xy)-T(y)T(x)$.
Thus every reverse defect annihilates $J$ on both sides.
Separate ultraweak continuity of multiplication gives
\[
 (1-z)T(xy)=(1-z)T(x)T(y),\qquad zT(xy)=zT(y)T(x).
\]
The algebra $zM$ has no nonzero abelian central summand,
since any such summand would annihilate $J$.

For $a\in zM$, choose an algebra automorphism $\gamma$ agreeing with $T$ at $T^{-1}(a)$ and put
$F=T\circ\gamma^{-1}$. Then $F(a)=a$. Since $\gamma^{-1}$ is multiplicative, the two identities in the
last display hold also for $F$. Thus for each $a\in zM$ the corresponding $F$ satisfies
\eqref{fixedanti} for all $x,y\in M$. Lemmas~\ref{obstruct} and~\ref{lem:large-dim} therefore
apply to $L=zM$ inside $M$. Removing the finitely many matrix summands of size at least three leaves a central
summand $N$ whose irreducible representations all have dimension at most two.

\step{The remaining central part}
There are no three mutually equivalent orthogonal nonzero projections in $N$.
An irreducible representation nonzero on one would have dimension at least three.
By \cite[Proposition~III.1.5.14]{Blackadar}, $N$ is therefore a direct sum of von Neumann
algebras of types $\mathrm I_1$ and $\mathrm I_2$. The type $\mathrm I_1$ part vanishes
because $zM$ has no nonzero abelian central summand. Thus $N\simeq M_2(B)$ with
$B=Z(N)$ by \cite[III.1.5.12]{Blackadar}.

Composing $T$ with the indicated transposes cancels every reversal,
yielding the automorphism $\Phi$. If the witnesses preserve the involution, then $T$
is isometric and both $T$ and $\Phi$ preserve adjoints. We may then choose $\gamma$
above to be a $*$-automorphism. The norm comparison for $a=e_{12}+2e_{23}$ in the
proof of Theorem~\ref{classify} rules out all matrix summands of $zM$ of size at least three.

\step{Realizing the transpose over an arbitrary abelian von Neumann algebra}
The only new issue in the converse is to obtain one unitary in $M_2(B)$ for each given $a\in M_2(B)$.
For every scalar two-by-two matrix $X$, the set
\[
 K_X=\{u\in\mathrm U(2):uXu^*=X^{\mathrm t}\}
\]
is nonempty by Example~\ref{ex:transpose}. We construct a Borel map $X\mapsto u(X)$ with $u(X)\in K_X$.
At stage $\ell$, cover each compact set of the preceding stage, starting with $\mathrm U(2)$,
by a finite ordered family of compact subsets of diameter at most $2^{-\ell}$.
Within the previously chosen set take the first subset meeting $K_X$.
For a fixed compact subset this condition is closed in $X$ by compactness and continuity.
At each stage the selection is Borel. Taking a fixed representative from each selected set yields
Borel functions of $X$ converging to the required choice.

For $a=[a_{ij}]\in M_2(B)$, set $C=C^*(1_B,a_{11},a_{12},a_{21},a_{22})$.
The map $\chi\mapsto[\chi(a_{ij})]$ identifies the spectrum of $C$ with a compact
subset $\Omega$ of $M_2(\C)$, with the $a_{ij}$ as coordinate functions.
By the Borel functional calculus \cite[III.5.2.13]{Blackadar}, the inclusion
$C(\Omega)\simeq C\subseteq B$ extends to a unital $*$-homomorphism from the bounded
Borel functions on $\Omega$ into $W^*(C)\subseteq B$.
Applying it entrywise to $u|_\Omega$ gives a unitary $v\in M_2(B)$ with $vav^*=a^{\mathrm t}$.

The finitely many larger scalar factors use ordinary similarities.
Together with the identity on $M_0$ these give a witness for $\tau$ at $\Phi(x)$ for each $x\in M$.
Composing with $\Phi$ yields a witness for $T$ at $x$.
If $r=0$ and $\Phi$ preserves the involution, this witness is a $*$-automorphism.
\end{proof}

\begin{corollary}\label{II1}
Let $M$ be a nonzero von Neumann algebra of type~$\mathrm{II}_1$.
Every surjective complex-linear local algebra automorphism of $M$ is an algebra automorphism.
In particular, no algebra anti-automorphism of $M$ satisfies \eqref{eq:pointwise}.
\end{corollary}
\begin{proof}
A type~$\mathrm{II}_1$ algebra has no nonzero type~I central summand.
The transposition part in Theorem~\ref{vntheorem} therefore vanishes.
A bijection which is both multiplicative and anti-multiplicative would make $M$ abelian,
a contradiction.
\end{proof}

This answers Liu and Wong's question \cite[Problem~2.4]{LiuWong} in the negative.
On $\ell^\infty(\N,M_2(\C))=M_2(\ell^\infty(\N))$, transposition in every coordinate is realized at
each element by a unitary conjugation, even for constant nonscalar sequences.
The implementing unitaries form a bounded sequence, whereas in Example~\ref{ex:coordinates}
convergence of the matrix sequence imposes a further restriction.


\begin{thebibliography}{99}
\raggedright
\setlength{\itemsep}{3pt plus 0.5pt minus 0.5pt}
\interlinepenalty=6000
\bibitem{AK2012} Sh. A. Ayupov and K. K. Kudaybergenov, \emph{2-local derivations and automorphisms on $B(H)$}, J. Math. Anal. Appl. \textbf{395} (2012), 15--18. \href{https://doi.org/10.1016/j.jmaa.2012.04.064}{doi:10.1016/j.jmaa.2012.04.064}.
\bibitem{AK} Sh. A. Ayupov and K. K. Kudaybergenov, \emph{2-local derivations on von Neumann algebras}, Positivity \textbf{19} (2015), 445--455. \href{https://doi.org/10.1007/s11117-014-0307-3}{doi:10.1007/s11117-014-0307-3}.
\bibitem{AKK} Sh. A. Ayupov, K. K. Kudaybergenov and T. S. Kalandarov, \emph{2-local automorphisms on $AW^*$-algebras}, in \emph{Positivity and Noncommutative Analysis}, Trends Math., Birkh\"auser/Springer, Cham, 2019, pp.~1--13. \href{https://doi.org/10.1007/978-3-030-10850-2_1}{doi:10.1007/978-3-030-10850-2\_1}.
\bibitem{Survey} Sh. A. Ayupov, K. K. Kudaybergenov and A. M. Peralta, \emph{A survey on local and 2-local derivations on $C^*$- and von Neumann algebras}, in \emph{Topics in Functional Analysis and Algebra}, Contemp. Math., vol.~672, Amer. Math. Soc., Providence, RI, 2016, pp.~73--126. \href{https://doi.org/10.1090/conm/672/13462}{doi:10.1090/conm/672/13462}.
\bibitem{Blackadar} B. Blackadar, \emph{Operator Algebras: Theory of $C^*$-Algebras and von Neumann Algebras}, Encyclopaedia of Mathematical Sciences, vol.~122, Springer-Verlag, Berlin, 2006. \href{https://doi.org/10.1007/3-540-28517-2}{doi:10.1007/3-540-28517-2}. Theorem numbering follows the \href{https://www.bruceblackadar.com/Mathematics/Cycr.pdf}{author's revision of February~8, 2017}.
\bibitem{BS} M. Bre\v{s}ar and P. \v{S}emrl, \emph{On local automorphisms and mappings that preserve idempotents}, Studia Math. \textbf{113} (1995), 101--108. \href{https://doi.org/10.4064/sm-113-2-101-108}{doi:10.4064/sm-113-2-101-108}.
\bibitem{CP} J. C. Cabello and A. M. Peralta, \emph{Weak-2-local symmetric maps on $C^*$-algebras}, Linear Algebra Appl. \textbf{494} (2016), 32--43. \href{https://doi.org/10.1016/j.laa.2015.12.024}{doi:10.1016/j.laa.2015.12.024}.
\bibitem{CP2017} J. C. Cabello and A. M. Peralta, \emph{On a generalized \v{S}emrl's theorem for weak 2-local derivations on $B(H)$}, Banach J. Math. Anal. \textbf{11} (2017), 382--397. \href{https://doi.org/10.1215/17358787-0000009X}{doi:10.1215/17358787-0000009X}.
\bibitem{CS} M. J. Colbrook and G. Stepaniants, \emph{Spectral isometries of unital $C^*$-algebras}, preprint (2026). \href{https://arxiv.org/abs/2610.40470}{arXiv:2610.40470}.
\bibitem{Cuntz} J. Cuntz, \emph{On the continuity of semi-norms on operator algebras}, Math. Ann. \textbf{220} (1976), 171--183. \href{https://doi.org/10.1007/BF01351703}{doi:10.1007/BF01351703}.
\bibitem{EPR} A. B. A. Essaleh, A. M. Peralta and M. I. Ram\'irez, \emph{Weak-local derivations and homomorphisms on $C^*$-algebras}, Linear Multilinear Algebra \textbf{64} (2016), 169--186. \href{https://doi.org/10.1080/03081087.2015.1028320}{doi:10.1080/03081087.2015.1028320}.
\bibitem{EPRcorr} A. B. A. Essaleh, A. M. Peralta and M. I. Ram\'irez, \emph{Corrigendum: Weak-local derivations and homomorphisms on $C^*$-algebras}, Linear Multilinear Algebra \textbf{64} (2016), 1009--1010. \href{https://doi.org/10.1080/03081087.2016.1142171}{doi:10.1080/03081087.2016.1142171}.
\bibitem{Fell} J. M. G. Fell, \emph{The structure of algebras of operator fields}, Acta Math. \textbf{106} (1961), 233--280. \href{https://doi.org/10.1007/BF02545788}{doi:10.1007/BF02545788}.
\bibitem{Gardner} L. T. Gardner, \emph{On isomorphisms of $C^*$-algebras}, Amer. J. Math. \textbf{87} (1965), 384--396. \href{https://doi.org/10.2307/2373010}{doi:10.2307/2373010}.
\bibitem{GK} I. Gogi\'c and B. Kuzma, \emph{The Kaplansky--Aupetit conjecture for $C^*$-algebras}, preprint (2026). \href{https://arxiv.org/abs/2611.29761}{arXiv:2611.29761}.
\bibitem{HersteinJordan} I. N. Herstein, \emph{Jordan homomorphisms}, Trans. Amer. Math. Soc. \textbf{81} (1956), 331--341. \href{https://doi.org/10.1090/S0002-9947-1956-0076751-6}{doi:10.1090/S0002-9947-1956-0076751-6}.
\bibitem{Herstein} I. N. Herstein, \emph{Jordan derivations of prime rings}, Proc. Amer. Math. Soc. \textbf{8} (1957), 1104--1110. \href{https://doi.org/10.1090/S0002-9939-1957-0095864-2}{doi:10.1090/S0002-9939-1957-0095864-2}.
\bibitem{HL} W. Huang and J. Li, \emph{2-local derivations on $C^*$-algebras}, Bull. Korean Math. Soc. \textbf{61} (2024), 813--823. \href{https://doi.org/10.4134/BKMS.b230431}{doi:10.4134/BKMS.b230431}.
\bibitem{HLL} W. Huang, J. Li and S. Li, \emph{The 2-local derivations of $C^*$-algebras and group algebras}, preprint (2026). \href{https://arxiv.org/abs/2612.15620}{arXiv:2612.15620}.
\bibitem{Johnson} B. E. Johnson, \emph{Local derivations on $C^*$-algebras are derivations}, Trans. Amer. Math. Soc. \textbf{353} (2001), 313--325. \href{https://doi.org/10.1090/S0002-9947-00-02688-X}{doi:10.1090/S0002-9947-00-02688-X}.
\bibitem{JP} E. Jord\'a and A. M. Peralta, \emph{Inner derivations and weak-2-local derivations on the $C^*$-algebra $C_0(L,A)$}, Integral Equations Operator Theory \textbf{89} (2017), 89--110. \href{https://doi.org/10.1007/s00020-017-2390-x}{doi:10.1007/s00020-017-2390-x}.
\bibitem{Kadison} R. V. Kadison, \emph{Irreducible operator algebras}, Proc. Natl. Acad. Sci. USA \textbf{43} (1957), 273--276. \href{https://doi.org/10.1073/pnas.43.3.273}{doi:10.1073/pnas.43.3.273}.
\bibitem{KadisonLocal} R. V. Kadison, \emph{Local derivations}, J. Algebra \textbf{130} (1990), 494--509. \href{https://doi.org/10.1016/0021-8693(90)90095-6}{doi:10.1016/0021-8693(90)90095-6}.
\bibitem{KimKim2004} S. O. Kim and J. S. Kim, \emph{Local automorphisms and derivations on $M_n$}, Proc. Amer. Math. Soc. \textbf{132} (2004), 1389--1392. \href{https://doi.org/10.1090/S0002-9939-03-07171-5}{doi:10.1090/S0002-9939-03-07171-5}.
\bibitem{LarsonSourour} D. R. Larson and A. R. Sourour, \emph{Local derivations and local automorphisms of $\mathcal B(X)$}, in \emph{Operator Theory: Operator Algebras and Applications}, Part~2, Proc. Sympos. Pure Math., vol.~51, Amer. Math. Soc., Providence, RI, 1990, pp.~187--194. \href{https://doi.org/10.1090/pspum/051.2/1077437}{doi:10.1090/pspum/051.2/1077437}.
\bibitem{LiuWong} J.-H. Liu and N.-C. Wong, \emph{Local automorphisms of operator algebras}, Taiwanese J. Math. \textbf{11} (2007), 611--619. \href{https://doi.org/10.11650/twjm/1500404747}{doi:10.11650/twjm/1500404747}.
\bibitem{Molnar2003} L. Moln\'ar, \emph{Local automorphisms of operator algebras on Banach spaces}, Proc. Amer. Math. Soc. \textbf{131} (2003), 1867--1874. \href{https://doi.org/10.1090/S0002-9939-02-06786-2}{doi:10.1090/S0002-9939-02-06786-2}.
\bibitem{Molnar2019} L. Moln\'ar, \emph{On 2-local $*$-automorphisms and 2-local isometries of $B(H)$}, J. Math. Anal. Appl. \textbf{479} (2019), 569--580. \href{https://doi.org/10.1016/j.jmaa.2019.06.038}{doi:10.1016/j.jmaa.2019.06.038}.
\bibitem{Mori} M. Mori, \emph{On 2-local nonlinear surjective isometries on normed spaces and $C^*$-algebras}, Proc. Amer. Math. Soc. \textbf{148} (2020), 2477--2485. \href{https://doi.org/10.1090/proc/14949}{doi:10.1090/proc/14949}.
\bibitem{NP} M. Niazi and A. M. Peralta, \emph{Weak-2-local $*$-derivations on $B(H)$ are linear $*$-derivations}, Linear Algebra Appl. \textbf{487} (2015), 276--300. \href{https://doi.org/10.1016/j.laa.2015.09.028}{doi:10.1016/j.laa.2015.09.028}.
\bibitem{Pitts} D. R. Pitts, \emph{Norming algebras and automatic complete boundedness of isomorphisms of operator algebras}, Proc. Amer. Math. Soc. \textbf{136} (2008), 1757--1768. \href{https://doi.org/10.1090/S0002-9939-07-09172-1}{doi:10.1090/S0002-9939-07-09172-1}.
\bibitem{Ringrose} J. R. Ringrose, \emph{Automatic continuity of derivations of operator algebras}, J. London Math. Soc. (2) \textbf{5} (1972), 432--438. \href{https://doi.org/10.1112/jlms/s2-5.3.432}{doi:10.1112/jlms/s2-5.3.432}.
\bibitem{Semrl} P. \v{S}emrl, \emph{Local automorphisms and derivations on $B(H)$}, Proc. Amer. Math. Soc. \textbf{125} (1997), 2677--2680. \href{https://doi.org/10.1090/S0002-9939-97-04073-2}{doi:10.1090/S0002-9939-97-04073-2}.
\bibitem{TT} J. Tomiyama and M. Takesaki, \emph{Applications of fibre bundles to the certain class of $C^*$-algebras}, Tohoku Math. J. (2) \textbf{13} (1961), 498--522. \href{https://doi.org/10.2748/tmj/1178244253}{doi:10.2748/tmj/1178244253}.
\bibitem{YF} B. Yang and X. Fang, \emph{Weak-2-local derivations on finite von Neumann algebras}, Linear Multilinear Algebra \textbf{66} (2018), 1520--1529. \href{https://doi.org/10.1080/03081087.2017.1363151}{doi:10.1080/03081087.2017.1363151}.
\bibitem{YH} B. Yang and C. Hou, \emph{Weak$^*$-2-local derivations on semi-finite von Neumann algebras}, Complex Anal. Oper. Theory \textbf{16} (2022), Article~55. \href{https://doi.org/10.1007/s11785-021-01192-6}{doi:10.1007/s11785-021-01192-6}.
\end{thebibliography}
\end{document}